\documentclass[twocolumn,amsthm]{autart}

\usepackage{graphicx}
\usepackage{amsmath,amssymb,amsfonts}
\usepackage{xcolor}
\usepackage{booktabs}
\usepackage{array}
\usepackage{subcaption} 

\newcommand{\vect}[1]{\boldsymbol{#1}}
\newcommand{\mat}[1]{\boldsymbol{#1}}

\DeclareMathOperator{\diag}{\text{diag}}
\DeclareMathOperator*{\argmax}{\rm{argmax}} 

\newtheorem{remark}{Remark}
\newtheorem{theorem}{Theorem}
\newtheorem{lemma}{Lemma}
\newtheorem{assumption}{Assumption}

\newtheorem{definition}{Definition}
\newtheorem{corollary}{Corollary}
\newtheorem{proposition}{Proposition}

\allowdisplaybreaks

\begin{document}

\begin{frontmatter}
\runtitle{Opinion--Action Coevolution in Social Dilemmas}  

\title{Emergence and Persistence of Cooperation in Social Dilemmas with Coevolving Opinions and Actions\thanksref{footnoteinfo}} 

\thanks[footnoteinfo]{This paper was not presented at any IFAC 
meeting. E. C.
Davidson is supported by the Australian Government with a Research
Training Program scholarship. M. Ye is supported by the Australian
Government through the Australian Research Council (DE250100199) and
Office of National Intelligence (NI240100203). Corresponding author: Ella~C.~Davidson, \texttt{connor.davidson@adelaide.edu.au}.}

\author[adelaide]{Ella C. Davidson},
\author[torino]{Lorenzo Zino},
\author[groningen]{Ming Cao},
\author[adelaide]{Mengbin Ye}

\address[adelaide]{Adelaide Data Science Centre, Adelaide University, Adelaide, SA, Australia}  
\address[torino]{Department of Electronics and Telecommunications, Politecnico di Torino, Turin, Italy}

\address[groningen]{Engineering and Technology Institute Groningen (ENTEG), University of Groningen, Groningen, The Netherlands}
          

\begin{abstract}                          
We study the emergence and persistence of cooperation in social systems by introducing a mathematical model that captures the coevolution of opinions and actions for a population of players facing a social dilemma. Specifically, we assume each player participates in a public goods game, in which they decide whether to cooperate or defect. Simultaneously, players also hold and share opinions about which action they prefer. Following a game-theoretic process, players asynchronously seek to maximise their individual payoff by updating their action and opinion in response to the public-good incentive, social influence, and the desire to maintain consistency between their action and opinion. For undirected networks, we establish conditions under which the all-defection and all-cooperation consensus states are equilibria, and we derive an explicit region of attraction that illustrates how opinion sharing and a willingness to maintain self-consistency can jointly favour the emergence of cooperation. Under additional homogeneity assumptions, we further characterise the existence of equilibria in which cooperators and defectors coexist, and establish conditions for convergence to such equilibria. Finally, Monte Carlo simulations explore the persistence of cooperation, elucidating the role of the public-good incentive in protecting it.
\end{abstract}

\end{frontmatter}

\section{Introduction}\label{sec:intro}

The emergence and persistence of cooperation in a population when faced with a social dilemma is a fundamental problem of interest in the biological, social, and behavioural sciences~\cite{kollock_dilemmas_1998,dawes1980social}. The problem arises when individuals must choose between cooperation, which benefits society but is individually costly, and defection, which benefits themselves at the expense of the collective good~\cite{kollock_dilemmas_1998}. Game theory suggests that defection (also known as free-riding) is the rational choice from the perspective of a selfish individual seeking to maximise their own reward~\cite{Bramoull2007}. However, abundant cooperation, which provides greater benefits to the entire population, is observed in many real-world scenarios.

Collective action is the mobilisation of a group to participate in a movement in pursuit of institutional or societal change~\cite{thomas_dime_2024}. It is a classical social dilemma~\cite{cantoni_protests_2024}, because participating in protests and social movements can be costly at the individual level and require enough people to have a chance of success~\cite{biggs_protest_size_2018}. However, when successful, the collective rights and welfare of society as a whole (or, in some instances, a specific repressed group) increase significantly. Crucially, participation in various real-world collective action movements persists, indicating that cooperation is present in such dilemmas. 

A functional democracy relies on the participation of its people in democratic processes, which can pose a social dilemma. For instance, voting (i.e. cooperation) can yield benefits to the entire population if done en masse. However, from an individual perspective, it is often easier not to participate (i.e. defect). The decline of democratic processes and trust in democratic institutions in many liberal countries has become such a critical problem that it is now termed \textit{democratic backsliding}---a \textit{``discontinuous series of incremental actions''} that erode a country's democratic processes, including the public's trust in democratic institutions~\cite{waldner_dem_backslide_2018}. The examples of collective action and democratic backsliding highlight the need to study cooperation in social dilemmas, including when cooperation can persist over time across large parts of a population, even if some individuals defect.

From a game-theoretic perspective, defection is the best response in social dilemmas. And yet, collective action and the decades-long stability of democratic countries indicate that cooperation occurs consistently in the real world. The following question naturally arises: \emph{When and why do people cooperate in the face of social dilemmas?} Social psychologists have investigated this question, deriving several relevant conclusions. First, expressed cooperative tendencies are facilitated by both personal norms and social influence~\cite{gavrilets_coevolution_2024}. Second, the collective action literature has established clear evidence that a person's beliefs, attitudes, and psychological drivers (all of which evolve as the movement gains or loses traction) are central to whether they engage or disengage with a movement~\cite{louis2022failure,nardini_BLM_2021}. One reason why people choose to engage with democratic activities is social cohesion, i.e. the connectedness that binds people and diverse groups within a society~\cite{odonnell_aus_social_cohesion_2025}, which is often described as the foundation for democracy and equitable development~\cite{undp_social_cohesion_2020}. At the same time, an individual's action and opinion are not always aligned; for example, in the classic case of unpopular norms~\cite{smerdon_unpopularNorms_2020}, a group exhibits collective behaviour disapproved of by most of its members. 

Beyond the social psychology literature, various mechanisms have been shown to support the emergence of cooperation, including peer punishment~\cite{abbink_punish_2017},  reciprocity~\cite{gouldner_reciprocity_1960,fehr1998reciprocity}, reputation~\cite{Elokda2023}, and network structure~\cite{nowak_cooperation_2006,nowak1992evolutionary,santos2005graph}. 
Besides these mechanisms, other factors that may promote cooperation, such as individuals' opinions, remain largely unexplored. Moreover, the above evidence that the mechanisms shaping an individual's actions and opinions can be deeply intertwined motivates us to develop a mathematical framework for their coevolution in social dilemmas. In developing and studying this model, we aim to understand when cooperation can emerge and persist specifically due to opinions and their evolution through social influence~\cite{degroot_reaching_1974}.

\subsection{Literature Review on Coevolutionary Models}\label{ssec:lit_review}

Models of opinion dynamics and collective decision-making have traditionally been developed as two separate and rich streams of literature. Opinion formation models have been fundamental in understanding social power and phenomena, such as consensus, antagonistic interactions that lead to polarisation, and discrepancies between private and expressed opinions~\cite{proskurnikov2018tutorial,ye2025social,bernardo2024bounded}. Simultaneously, evolutionary game theory has emerged as a powerful tool for describing how people repeatedly and strategically revise their actions as they interact with others, aiming to obtain payoffs or rewards~\cite {Szab2007,sandholm2020evolutionary,Quijano2017}.

Despite evidence of a complex intertwining between opinions and actions, as noted above, few mathematical models have been proposed to capture their coevolution. The continuous-opinion discrete-action (CODA) model and its extensions provided important  contributions~\cite{martins_coda_2008,ceragioli_coda_2018,tang_coda_2021}. However, this framework assumes an individual's action is a quantisation of their opinion, limiting its ability to capture the inherent difference between one's action and opinion. 

More recently, a coevolutionary framework was proposed using evolutionary game theory to unify opinion dynamics and collective decision-making problems~\cite{ye_magazine_coevolution_2026}. Thus far, the framework has focused on actions that can be described by individuals playing network coordination~\cite{aghbolagh_coevolutionary_2023,raineri_coevolving_2026} and anti-coordination games~\cite{liang_coevolution_2025}. Related work has also explored the roles of homophily and peer pressure~\cite{song_ecc_2026}. 
However, coordination and anti-coordination games do not capture the tension of social dilemmas, in which individually beneficial actions undermine the collective good and reduce social welfare. Park et al.~\cite{park_opinions_2021} integrated a public goods game (PGG) within a continuous-time opinion dynamics model, building on a framework similar to CODA models. Gavrilets and Richerson~\cite{gavrilets2017collective} considered a payoff structure that accounted for nature- and culture-focused terms to study evolutionary dynamics in social dilemmas through simulations. Besides this, relatively few coevolutionary models have considered social dilemmas.

\subsection{Contributions of This Work}\label{ssec:contributions}

We propose a coevolutionary model that describes a population of players engaged in decision-making for a PGG and in opinion dynamics driven by social influence. The unified game-theoretic formulation is analytically tractable and builds on our preliminary work in~\cite{davidson_coevolutionary_2026}. The key contributions of this paper concern equilibria and their convergence properties under best-response updating of players' actions and opinions. First, we examine consensus equilibria, i.e. equilibria in which all players choose to defect or cooperate, and hold opinions aligned with their choice. We establish conditions under which such equilibria can exist, and then identify regions of attraction to the all-defection and all-cooperation consensus equilibria. The latter result gives insight into when cooperation can emerge. Parameter settings that ensure the all-defection consensus state is globally attractive are also established, providing insight into situations for which cooperation cannot survive.

We then consider coexistence equilibria, whereby there are both cooperators and defectors (whose opinions are aligned with their action). We establish analytical conditions under which a coexistence equilibrium can exist, as well as separate conditions that characterises a region of attraction for a coexistence equilibrium, providing insights that help protect cooperators against free-riders. Finally, we present a campaign of Monte Carlo simulations to explore when cooperators can persist in the presence of defectors. Across our findings, key themes emerge. In particular, a necessary condition is that the public-good incentive must be sufficiently high for cooperation to emerge and persist. Once this necessary condition is met, strong opinion dynamics and a desire for self-consistency (an individual's action and opinion align) promote cooperation more broadly.


The rest of the paper is organised as follows. We introduce mathematical preliminaries in Section~\ref{sec:prelim}. Section~\ref{sec:model} presents the model, with exemplar simulations. Consensus and coexistence scenarios are studied in Sections~\ref{sec:consensus} and~\ref{sec:coexistence}, respectively. Section~\ref{sec:conclusion} concludes the paper.

\section{Mathematical Preliminaries}\label{sec:prelim}


\textit{Notation:} Real, non-negative real, and non-negative integer numbers are denoted by $\mathbb{R}$, $\mathbb R_+$, and $\mathbb{Z}_+$, respectively. Bold lower- and upper-case fonts denote a vector $\vect{x}$ and matrix $\vect{A}$, respectively, with the $i^{\text{th}}$ component being $x_i$ and the $j^{\text{th}}$ entry in the $i^{\text{th}}$ row being $a_{ij}$, respectively. The all-$1$ and all-$0$ column vectors and the identity matrix are denoted by $\vect{1}$, $\vect 0$, and $\mat{I}$, respectively; with dimension understood within the context. 
The transpose of a vector $\vect{x}$ and matrix $\vect{A}$ is $\vect{x}^\top$ and $\vect{A}^\top$, respectively.

\textit{Graph Theory:} A weighted network is defined as a tuple $\mathcal{G} = (\mathcal{V}, \mathcal{E}, \mat W)$, where $\mathcal{V}=\{1,\dots,n\}$ is the set of $n$ nodes; $\mathcal{E}\subseteq\mathcal{V}\times\mathcal{V}$ is the edge set, whereby $(i,j)\in\mathcal{E}$ if and only if (iff) there is a link going from node $i$ to $j$; and $\boldsymbol{W}\in\mathbb{R}_+^{n\times n}$ is the weight/influence matrix, so that entry $w_{ji}>0\Longleftrightarrow (i,j) \in \mathcal{E}$. A network is undirected iff $\vect{W}=\vect{W}^\top$. We assume that $\mat W$ is \textit{row-stochastic}, i.e. the entries of each row sum to $1$.

\textit{Game Theory:} A game $\Gamma(\mathcal{V}, \mathcal{A}, \boldsymbol{\pi})$ is defined by a set of players $\mathcal{V}=\{1,\dots,n\}$; a set of strategies $\mathcal{A}$ that the players can choose (assumed here to be the same for all players); and a payoff vector $\boldsymbol{\pi}=[\pi_i, \dots, \pi_n]^\top$, where $\pi_i:\mathcal{A}^n\rightarrow\mathbb{R}$ is the payoff function for player~$i\in \mathcal{V}$. We let $z_i \in \mathcal{A}$ be the strategy of player $i$, which can be a scalar or vector and discrete or continuous. The vector $\vect{z}=[z_1,\dots,z_n]\in\mathcal A^{n}$ gathers the strategies of all players. Given a player $i\in\mathcal V$, we denote by $\vect{z}_{-i}=[z_1,\dots,z_{i-1},z_{i+1},\dots,z_n]\in\mathcal A^{n-1}$ the vector of the strategies of all players, except for~$i$. The payoff that player~$i$ receives for selecting a strategy $z_i\in\mathcal A$ is dependent on the action of the others $\vect{z}_{-i}$, so it is denoted as $\pi_i(z_i,\vect{z}_{-i})$. We recall the following concepts~\cite{sandholm2020evolutionary}.
\begin{definition}\label{def:BR}\rm
    Given a game $\Gamma(\mathcal{V}, \mathcal{A}, \boldsymbol{\pi})$, and the strategy profile $\vect{z}\in\mathcal A^n$, the \emph{best-response set} for~$i\in \mathcal{V}$ is 
        $\mathcal{B}_i(\pi_i(\cdot,\vect{z}_{-i})):= \argmax\nolimits_{{z}_i\in \mathcal{A}} \ \vect \pi (z_i,\vect{z}_{-i})$.
\end{definition}

\begin{definition}\rm
    Given a game $\Gamma(\mathcal{V}, \mathcal{A}, \boldsymbol{\pi})$, a \emph{Nash equilibrium} (NE) $\vect{z}^*=[z_1^*,\dots,z_n^*]\in\mathcal A^{n}$ is a strategy profile such that
        $z_{i}^* \in \mathcal{B}_i( \pi_i(\cdot,\boldsymbol{z}^*_{-i}))$, for all $i\in\mathcal V$.
\end{definition}

\subsection{Public Goods Game}\label{ssec:pgg}

We consider the set of players $\mathcal{V}$ participating in the simplest implementation of a PGG, termed a ``\textit{linear rewards}'' PGG, for analytical tractability~\cite{Bramoull2007}. The modelling framework can be readily extended to incorporate more sophisticated (e.g. nonlinear and spatial) versions of the PGG.  

Each player decides whether or not to contribute to the public good, which we refer to as ``cooperate" or ``defect", respectively. Player~$i$'s decision is denoted by $x_i \in \{0,1\}$, with $x_i=0$ and $x_i=1$ representing defection and cooperation, respectively. The action vector $\vect{x}=[x_1, \dots, x_n]^\top \in \{0,1\}^n$ holds all $n$ player decisions. If player~$i$ cooperates, they contribute a unit amount to the public good. Regardless of whether they have cooperated, each player receives a reward, with the amount dependent on how many players have cooperated.

The linear rewards payoff function is equal to
\begin{align}\label{eq:payoff_PGG}
    \pi_i^{a}(x_i,\vect{x_{-i}}) \! = \! \dfrac{r}{n}\sum_{j\in \mathcal{V}}x_j \! - \! x_i=\dfrac{r}{n}\hspace{-.05cm}\sum_{j\in\mathcal V\setminus\{i\}}\hspace{-.15cm}x_j\!-\!\frac{n\!-\!r}{n}x_i,
\end{align}
The public good is the sum of all contributions multiplied by a constant $r\in(1,n)$, and is shared equally among all players. Thus, the payoff player~$i$ receives is said share of the PGG, diminished by their own unit contribution. The constant $r\in(1,n)$ is the public-good incentive~\cite{Bramoull2007} and is central to the social dilemma, representing a benefit-to-cost ratio. Under this setting, it is clear that all-cooperation would be desirable both from a collective perspective and for each individual. In fact, since $r>1$, when all players cooperate, each individual receives a reward of $r-1>0$. However, it is evident from the second expression in \eqref{eq:payoff_PGG} that regardless of the state of the others, $\vect x_{-i}$, the best response for a player is always to defect, since $r<n$. Hence, the only NE is $\vect x = \vect 0$,  where each player receives $0$, which is not optimal either collectively or for the single player when compared to the all-cooperation scenario, illustrating the dilemma. 


\subsection{Opinion Dynamics}\label{ssec:opinions}

To model the evolution of players' opinions, we use the empirically validated French--DeGroot model~\cite{degroot_reaching_1974,becker_degroot_2017}.
Each player~$i\in \mathcal V$ is assigned a continuous variable $y_i\in [0,1]$, which represents player~$i$'s opinion. The opinions of the $n$ players are held in the opinion vector $\vect{y}=[y_1, \dots, y_n]^\top \in [0,1]^n$. Players share their opinions on a social network $\mathcal G=(\mathcal V, \mathcal E,\mat W)$ at discrete time-steps $t\in\mathbb Z_+$, resulting in opinion evolution through social influence. The French--DeGroot model can be cast as a game~\cite{ghaderi_opinion_2014,Groeber2014,marden_cooperative_2009}; player~$i$'s payoff for holding opinion ${y}_i$ is
\begin{equation}\label{eq:opinion}
    \pi_i^{o}(y_i,\vect{y}_{-i}) = -\dfrac{1}{2}\sum\nolimits_{j \in \mathcal{V}}w_{ij}(y_i - y_j)^2.
\end{equation}
The model allows $w_{ii} > 0$ (self-loops in $\mathcal G$), which adds social inertia to the dynamics. In a game-theoretic context, the summand involving $w_{ii}$ should then be written as $w_{ii}(y_i-\tilde y_i)^2$, where we treat $\tilde y_i$ as the opinion of another (virtual) player; for further context, see~\cite{aghbolagh_coevolutionary_2023}.

\section{Coevolutionary Model and Key Properties}\label{sec:model}

In this section, we propose our novel coevolutionary framework, combining the PGG and French-DeGroot games into a coevolutionary game, which is then endowed with dynamics through best-response updating.

\subsection{Coevolutionary Game}\label{ssec:coev_model}


Each player~$i\in\mathcal V$ participates in the PGG, deciding whether to defect, $x_i=0$, or to cooperate, $x_i=1$. Simultaneously, they hold an opinion, $y_i \in [0,1]$, representing their support (or preference) for cooperating. More specifically, a player~$i$ fully supporting defection and cooperation correspond to $y_i=0$ and $y_i=1$, respectively. We emphasise the distinction between a player's action ($x_i$) and their opinion ($y_i$), noting the two need not be aligned. Player~$i$'s strategy is defined as the joint variable $z_i = (x_i, y_i)$, and the \textit{state of the system} is $\vect{z} = (\vect x, \vect y)$, i.e. the $2n$-dimensional pair of action and opinion vectors.

We define the payoff function of the coevolutionary game for player~$i$ selecting strategy $z_i = (x_i, y_i)$, given the strategy of other players $\vect{z}_{-i}$, as
\begin{align}\label{eq:full_payoff}
    \pi_i(z_i,\vect{z}_{-i}) &= \alpha_i\pi_i^{a}(x_i,\vect{x_{-i}}) + \beta_i\pi_i^{o}(y_i,\vect{y_{-i}}) \notag \\ 
    & \qquad - \frac{1}{2}\lambda_i(x_i-y_i)^2,
\end{align}
with $\pi_i^{a}(x_i,\vect{x_{-i}})$ and $\pi_i^{o}(y_i,\vect{y_{-i}})$ being the payoff functions from Eqs.~(\ref{eq:payoff_PGG}--\ref{eq:opinion}). The parameters $\alpha_i,\beta_i,\lambda_i \in [0,1]$ represent the weight placed by player~$i$ on the PGG reward, the social influence of others' opinions, and the desire to ensure consistency between their action and opinion (termed \textit{self-consistency} for short), respectively. Without any loss of generality, we assume that the three parameters lie on the simplex, i.e. $\alpha_i + \beta_i + \lambda_i = 1$ from which \eqref{eq:full_payoff} can be interpreted as a convex combination of the three terms, and the parameters are \textit{relative} weights.

\begin{definition}\label{d:coev_game}\rm
    The \emph{coevolutionary game} is defined as $\Gamma(\mathcal{V}, \mathcal{A}, \boldsymbol{\pi})$, played by a set of $\mathcal V=\{1,\dots,n\}$ players on the graph $\mathcal G = (\mathcal{V},\mathcal E, \mat W)$, with strategy set $\mathcal A = \{0,1\}\times[0,1]$ and payoff vector function $\vect{\pi} = [\pi_1, \dots, \pi_n]^\top$, where $\pi_i$ is defined in~\eqref{eq:full_payoff}.
\end{definition}
    One can introduce prejudice by adding an additional term in~\eqref{eq:opinion}, i.e. using a Friedkin--Johnsen model instead of a French--DeGroot model  (see~\cite{aghbolagh_coevolutionary_2023,davidson_coevolutionary_2026}). 


\subsection{Player Dynamics}

At each discrete time-step $t \in \mathbb{Z}_+$, a single player becomes active and revises their strategy.  We let $\sigma(t): \mathbb Z_+ \to \mathcal V$ denote the sequence of active players.
\begin{assumption}\label{assumption:revision_sequence}
    There exists a constant $T<\infty$ such that $\cup_{s=0}^{T}\sigma(t+s) = \mathcal{V}$,  $\forall t \geq 0$.
\end{assumption}
Assumption~\ref{assumption:revision_sequence} is standard in networked systems with asynchronous updating~\cite{proskurnikov2018tutorial}; it ensures that each player activates at least once within a time window of $T$, and that this occurs infinitely often as $t\to\infty$. Importantly, this condition is highly general, allowing for a range of activation-sequence mechanisms, including deterministic (including periodic) and stochastic sequences.

We assume that an active player~$i$ updates their state by playing the best-response strategy for the coevolutionary game given the state of the system $\vect z(t)$. Thus, at time-step $t$, the active player~$i$ updates their strategy as 
\begin{equation}\label{eq:coev_br_general}
z_i(t+1) \in \mathcal{B}_i(\pi_i(\cdot,\vect{z}_{-i}(t))),
\end{equation}
while inactive players $j\neq i$ do not update, i.e. $z_j(t+1)=z_j(t)$. In general, \eqref{eq:coev_br_general} is an inclusion, since multiple elements can belong to the best-response set. In the following, we derive a closed-form expression for the best response, showing that for non-degenerate parameters, at most two strategies can belong to the best-response set: one with $x_i=0$ and one with $x_i=1$. In that scenario, we make the mild assumption that a player prefers to defect ($x_i=0$) due to inherent selfishness.

\subsection{Closed-Form Update Rule}

To express the update rule in \eqref{eq:coev_br_general} in a closed form, we need to first introduce the \textit{discriminant} quantity:
\begin{align}\label{eq:discriminant}
    \delta_i(\vect{y}(t)) \! = \! \alpha_i\left( \dfrac{r}{n} \! - \! 1 \right) \! + \! \frac{\beta_i\lambda_i}{\beta_i \! + \! \lambda_i}\bigg(\sum_{j \in \mathcal{V}}w_{ij}y_j(t) \! - \! \frac{1}{2}\bigg).
\end{align}
\begin{proposition}\label{prop:update_no_prej}
        Consider the coevolutionary game from Definition~\ref{d:coev_game}. If $\sigma(t)=\{i\}$, i.e. player~$i\in\mathcal V$ is active at time-step $t$, and updates using~\eqref{eq:coev_br_general}, then in fact
\begin{subequations}\label{eq:update_no_prej}
    \begin{align}
        & x_i(t+1) = s_i(\vect y(t)),\label{eq:update_action_no_prej}\\
        & y_i(t+1) =\dfrac{\beta_i}{\beta_i\!+\!\lambda_i} \sum_{j\in \mathcal{V}}w_{ij}y_j(t) + \dfrac{\lambda_i}{\beta_i\!+\!\lambda_i}  s_i(\vect y(t))\label{eq:update_no_prej_y}
    \end{align}
\end{subequations}
where
\begin{equation} \label{eq:update_s}
    s_i(\vect{y}(t)) = \left\{\begin{array}{ll}0&\text{if }\delta_i(\vect{y}(t))\leq 0,\\
    1&\text{if }\delta_i(\vect{y}(t))>0,\end{array}\right.
\end{equation}
with $\delta_i(\vect{y}(t))$ defined in~\eqref{eq:discriminant}.
\end{proposition}
The proof can be found in~\cite[Proposition~1]{davidson_coevolutionary_2026}. This result allows us to draw an  invariance result, with proof omitted as it is immediate from \eqref{eq:update_no_prej}.

\begin{lemma}\label{lemma:state_pos_invariant}
    Consider~\eqref{eq:update_no_prej} and suppose $\vect{z}(0) \in \{0,1\}^n \times [0,1]^n$. Then $\vect{z}(t) \in \{0,1\}^n \times [0,1]^n$ for all $t \geq 0$.
\end{lemma}

We now discuss some features of the dynamics and relevant interpretations. First, from~\eqref{eq:update_action_no_prej}, a player's action update is determined solely by the discriminant $\delta_i$ in \eqref{eq:discriminant}, which is a function of others' opinions $\vect{y}(t)$, but not of others' actions $\vect x(t)$. In other words, only the opinions of other players have a direct influence on a player's action $x_i(t+1)$. However, we note that $\delta_i$ contains the parameters $r$, $n$, and $\alpha_i$, indicating that the PGG also plays a role in determining $x_i(t+1)$; we also note that the first summand, which contains these parameters, is always negative. In the sequel, we will demonstrate that there are parameter values for which the sign of $\delta_i$ is independent of $\vect{y}$, and is uniquely shaped by the PGG. This feature highlights a key departure from the model of Aghbolagh et al.~\cite{aghbolagh_coevolutionary_2023}, which considered network coordination games instead of a PGG within the same coevolutionary framework; in that case, $\delta_i$ is explicitly dependent on both $\vect{x}$ and $\vect{y}$. Second,~\eqref{eq:update_no_prej_y} reveals that a player's updated opinion involves their neighbours' current opinion and their new action. This is a natural extension of the French--DeGroot model, which considers the former quantity. That a player's updated opinion is influenced by their own updated action highlights the coevolving nature of the dynamics and encourages a player to resolve any tension between their action and opinion. 

\begin{figure}
    \centering
    \includegraphics[width=0.95\linewidth]{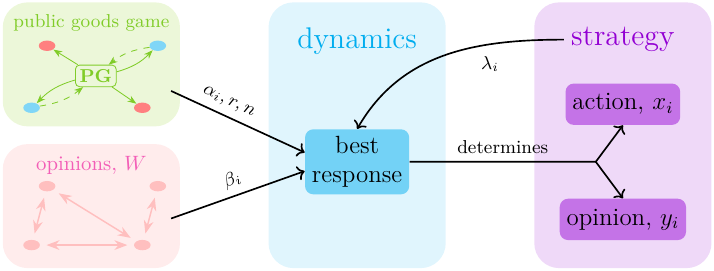}
    \caption{Schematic of the coevolutionary model. 
    }
    \label{fig:best_response}
\end{figure}

In summary, the \textit{coevolutionary model} is the dynamical system arising from the \textit{coevolutionary game} $\Gamma=(\mathcal{V}, \mathcal{A}, \vect{\pi})$ from Definition~\ref{d:coev_game} being played repeatedly over discrete time-steps, with a single player activating at each time-step to follow a best-response update, with the closed-form update rule derived in Proposition~\ref{prop:update_no_prej}. A schematic of the coevolutionary model is shown in Fig.~\ref{fig:best_response}.

A key focus of this paper are equilibria of the coevolutionary model, including existence of and convergence to various equilibria of interest within the context of social dilemmas. A state $\vect z^* = (\vect x^*, \vect y^*)$ is an equilibrium if \eqref{eq:update_no_prej} holds with $x_i(t+1) = x_i(t) = x_i^*$ and $y_i(t+1)=y_i(t)=y_i^*$ for all $i\in\mathcal V$. The following result relates the equilibria of the coevolutionary model to NEs of the coevolutionary game.
\begin{proposition}\label{prop:nash_equilibria}
   Under Assumption~\ref{assumption:revision_sequence}, the set of equilibria of the coevolutionary model in \eqref{eq:update_no_prej} is contained in the set of NEs of the coevolutionary game in Definition~\ref{d:coev_game}. 
\end{proposition}
    \begin{proof} If $\vect z^*$ is an equilibrium of the coevolutionary model, then $\vect z(t)=\vect z(t+1)= \ldots =\vect z(t+T) = \vect z^*$ with $T$ from Assumption~\ref{assumption:revision_sequence}. This implies that no player has revised their strategy; i.e. they are all playing a best-response strategy; so, $ z_i^*\in\mathcal{B}_i(\pi(\cdot,\vect z^*_{-i})), \forall i \in \mathcal{V}$. 
    \end{proof}

\begin{figure*}
    \centering
    \begin{subfigure}{0.316\textwidth}
    \includegraphics[width=\textwidth]{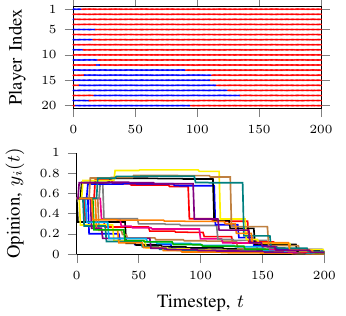}
    \caption{$y_i(0) = 0.55, \forall i \in \mathcal{V}$.}
    \label{fig:all_defect}
    \end{subfigure}
    \hfill
    \begin{subfigure}{0.31\textwidth}
        \includegraphics[width=\textwidth]{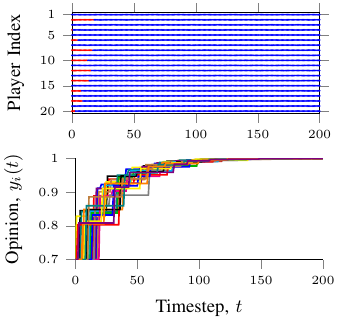}
    \caption{$y_i(0) = 0.7, \forall i \in \mathcal{V}$.}
    \label{fig:all_coop}
    \end{subfigure}
    \hfill
    \begin{subfigure}{0.31\textwidth}
        \includegraphics[width=\textwidth]{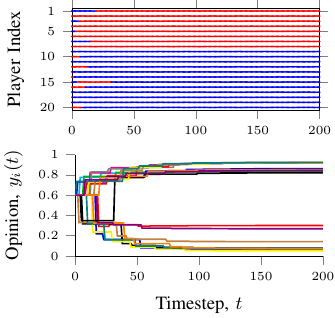}
    \caption{$y_i(0) = 0.6, \forall i \in \mathcal{V}$. }
    \label{fig:no_consensus}
    \end{subfigure}
    \caption{Examples on the same network with different $y_i(0)$. The top panel shows the actions taken by each player (indexed on the $y$-axis) over time. Blue and red correspond to cooperation and defection, respectively. The bottom panel shows the evolution of the players' opinions over time.}
    \label{fig:simulations}
\end{figure*}

For the rest of this paper, we study the coevolutionary model under the following assumption concerning the connectivity of the  network~$\mathcal{G}$ and the parameters from the payoff function in~\eqref{eq:full_payoff}. Specifically, we restrict our analysis to the non-degenerate scenarios in which all three mechanisms of PGG, opinion formation, and self-consistency, influence the coevolutionary dynamics. These assumptions are collected below.
\begin{assumption}\label{a:0}
   Suppose that $\alpha_i, \beta_i, \lambda_i \in (0,1), \forall i \in \mathcal{V}$. Suppose further that $\mat W=\mat W^\top$ is symmetric and irreducible, i.e. $\mathcal G$ is undirected and connected.
\end{assumption}
\begin{remark}
    Assumption~\ref{a:0} excludes the boundary scenarios of $\alpha_i=0$, $\beta_i=0$, or $\lambda_i=0$. When $\alpha_i=0$, the inherent dilemma of the PGG is absent, and the player's action is a direct reflection of their opinion. When $\beta_i=0$, the model reduces to a PGG (where the player always defects, since $\delta_i<0$), and their opinion is accordingly $y_i=0$. When $\lambda_i=0$, the action and opinion dynamics are uncoupled, following the known dynamics discussed.
\end{remark}

\subsection{Exemplar Simulations}\label{sec:num_simulations}

We now present three exemplar simulations to illustrate the dynamics of the mathematical model and the diverse range of equilibria that we will address in Sections~\ref{sec:consensus}--\ref{sec:coexistence}. 


We consider $n=20$ players on an undirected graph generated using the Watts--Strogatz network model, with an average degree of $4$ and a rewiring probability of $p=0.2$. We scale the edge weights to ensure that $\mat{W}$ is doubly stochastic following~\cite[Assumption 3]{raineri_cdc_2024} with Metropolis random walk weights. With Assumption~\ref{a:0} in place, we sample $\alpha_i$ from beta-distributions~\cite{mcdonald_beta_1995}, following~\cite[Section~III-A]{davidson_closedLoop_2025}. Specifically, for players $\{1, \hdots, 10\}$ we set the distribution mean at $0.4$, while for players $\{11, \hdots, 20\}$ we set it at $0.1$, with both distributions having variance $0.0023$. We set $\lambda_i = 0.3$ and $\beta_i = 1-(\alpha_i+\lambda_i)$, for all $i \in \mathcal{V}$. Thus players $\{1, \hdots 10\}$  place greater weight on the PGG ($\alpha_i>\beta_i$) and players $\{11, \hdots, 20\}$ place greater weight on others' opinions ($\beta_i>\alpha_i$). We set the public-good incentive at $r = 19$. 

The initial actions, $\vect x(0)$, are set so that players with odd- and even-numbered indices cooperate and defect, respectively. 
The only variables that differ between the three simulations are the players' initial opinions, $\vect y(0)$, and the activation sequence. Each player activates once over $20$ time-steps, with the sequence assigned by a random permutation, and repeated for $200$ time-steps. 

We consider three different scenarios. First, Fig.~\ref{fig:all_defect} shows the outcome when $y_i(0) = 0.55$, for all $i \in \mathcal{V}$. The top panel shows the players' actions over time (blue for cooperation, red for defection). By $t \approx 160$, all players are defecting. Meanwhile, the bottom panel shows that all opinions converge to $\vect y = \vect 0$. Thus, the entire population reaches an equilibrium in which all players defect and hold opinions that support defection. Of particular interest are players $12,14,16,18,$ and $20$, whose opinions and actions are not monotonic over time. 

In the second scenario, we set  $y_i(0) = 0.7$, for all $i \in \mathcal{V}$. In contrast to the previous scenario, Fig.~\ref{fig:all_coop} shows convergence to a configuration in which all players cooperate, and they fully support cooperation. This simulation suggests that stable cooperation can emerge as an NE within the coevolutionary model and be attractive.

In the third scenario, we set $y_i(0) = 0.6$, for all $i \in \mathcal{V}$. Figure~\ref{fig:no_consensus} showcases convergence to an equilibrium with no consensus among the players. Specifically, players $1$ to $8$ defect and players $9$ to $20$ cooperate, coexisting. 
This phenomenon is consistent with~\cite{nowak_cooperation_2006}, in which clusters of cooperators were described as overcoming a group of defectors. The players' opinions at equilibrium are shown in the bottom panel of Fig.~\ref{fig:no_consensus}, and interestingly, cooperating and defecting players hold opinions greater than and less than $0.5$, respectively. This indicates that every player is choosing the action that aligns with their opinion. Ye et al.~\cite{ye_magazine_coevolution_2026} showed that this is not always the case. Specifically, simulations indicate that in the presence of a committed minority, some players can support cooperation yet choose to defect; we reserve analytical treatment of this phenomenon for future work.

These simulations reveal the diverse and rich equilibria present in the model. This contrasts with the all-defection equilibrium being the only equilibrium of the PGG. In the following, we focus on characterising the equilibria that arose in our exemplary simulations. 

\section{Consensus Equilibria}\label{sec:consensus}

In this section, we study the consensus equilibria observed in Fig.~\ref{fig:all_defect} and \ref{fig:all_coop}, establishing conditions for their existence and characterising their regions of attraction. First, we provide a definition for consensus states:
\begin{definition}\label{def:consensus}We classify consensus states as follows:
\leavevmode\rm
    \begin{itemize}
        \item For an arbitrary $\vect y\in[0,1]^n$, an \emph{action consensus} is a state $\vect z = (\vect x, \vect y)$ with $x_i=x_j \ \forall i,j \in \mathcal{V}$. We call the action consensus state $\vect z = (\vect 0, \vect y)$ the \emph{all-defection} state, and $\vect z = (\vect 1, \vect y)$ the \emph{all-cooperation} state.
        \item For an arbitrary $\vect x\in\{0,1\}^n$, an \emph{opinion consensus} is a state with $y_i=y_j \ \forall i,j \in \mathcal{V}$; i.e. $\vect z = (\vect x, c\vect 1)$, $c\in [0,1]$.
        \item Finally, $\vect z = (\vect 0, \vect 0)$ is the \emph{all-defection consensus} state, and $\vect z = (\vect 1, \vect 1)$ is the \emph{all-cooperation consensus} state.
    \end{itemize}
\end{definition}

\subsection{Existence of the Consensus Equilibria}

We now  present a key lemma on convergence for a fixed action vector, useful for many subsequent analyses, with the proof reported in Appendix~\ref{lemma:unique_opinion_equilibrium_PROOF}.

\begin{lemma}\label{lemma:unique_opinion_equilibrium}
    Consider the coevolutionary model under Assumptions~\ref{assumption:revision_sequence} and~\ref{a:0}. Suppose the actions are fixed at some vector  $\vect{x}^* \in \{0,1\}^n$, i.e. $x_i(t+1) = x_i(t) = x_i^*$ for all $t \geq 0$. Then, there holds $\lim_{t\to\infty}\vect{y}(t) = \vect{y}^*$, with $ \vect{y}^* = (\mat{\Lambda} + \mat{I} - \mat{W})^{-1}\mat{\Lambda}\vect{x}^*$, where  $\mat{\Lambda} = \mathrm{diag}(\lambda_i/\beta_i)$.
\end{lemma}

The following result relates Lemma~\ref{lemma:unique_opinion_equilibrium} to the all-defection and all-cooperation consensus states.
\begin{corollary}\label{coro:consensus}
    Consider the coevolutionary model under Assumption~\ref{a:0}, with $\vect{z}^*=(\vect{x}^*, \vect{y}^*)$ an equilibrium of the model. Then,  $\vect{x}^* = \vect{0} \Rightarrow \vect{y}^* = \vect{0}$ and $\vect{x}^* = \vect{1} \Rightarrow \vect{y}^* = \vect{1}$.
\end{corollary}
\begin{proof}
The first claim comes from the expression of $\vect y^*$ from Lemma~\ref{lemma:unique_opinion_equilibrium}. 
For the second,
substituting $\vect{z}^* = (\vect{1}, \vect{y}^*)$ into the equilibrium expression yields $(\mat{\Lambda} + \mat{I} - \mat{W})\vect{y}^*=\mat{\Lambda}\vect{1}$. Given $\mat{W}\vect{1} = \vect{1}$, one can verify that $\vect{y}^* = \vect{1}$ is a solution and invertibility of $\mat{\Lambda} + \mat{I} - \mat{W}$ yields uniqueness. Lemma~\ref{lemma:unique_opinion_equilibrium} ensures convergence to $\vect{y}^*$.
\end{proof}

We are now ready to present our first result on the existence of consensus equilibria, with the proof reported in Appendix~\ref{theorem:equilibria_PROOF}.


\begin{theorem}\label{theorem:equilibria}
    Under Assumption~\ref{a:0}, the all-defection consensus state $(\vect{0},\vect{0})$ is always an equilibrium of the coevolutionary model. Moreover, it is the unique equilibrium of the coevolutionary model if there holds
    \begin{align}\label{eq:all_D_unique}
        \frac{\beta_i\lambda_i}{\beta_i+\lambda_i} \leq 2\alpha_i\left(1-\frac{r}{n}\right),
    \end{align}
    for all $i\in \mathcal V$. The all-cooperation consensus state $(\vect{1},\vect{1})$ is an equilibrium of the model if for all $i\in \mathcal V$
    \begin{align}\label{eq:all_coop}
        \frac{\beta_i\lambda_i}{\beta_i+\lambda_i} > 2\alpha_i\left(1-\frac{r}{n}\right).
    \end{align}
\end{theorem}

The conditions in Eqs.~(\ref{eq:all_D_unique}--\ref{eq:all_coop}) illustrate the relationship between self-consistency and opinion dynamics (left-hand side) and the PGG (right-hand side): all-cooperation can emerge as an equilibrium when the self-consistency and opinion dynamics terms compensate for the inherent advantage of defection in the PGG. 

\subsection{Convergence to the Consensus Equilibria}\label{ssec:region_attract}

Having addressed the existence question for consensus equilibria, we now turn to convergence. When \eqref{eq:all_D_unique} holds for a player~$i\in\mathcal V$, one can observe that this implies that $\delta_i \leq 0$ uniformly in $\vect y$, and thus, when revising their strategy, an active player will always defect. This fact allows us to combine Lemma~\ref{lemma:unique_opinion_equilibrium} with Theorem~\ref{theorem:equilibria} to obtain a sufficient condition for the all-defection equilibrium to be globally attractive, as summarised in the following. 

\begin{proposition}\label{prop:defect_con}
    Consider the coevolutionary model under Assumptions~\ref{assumption:revision_sequence} and~\ref{a:0}. Suppose that \eqref{eq:all_D_unique} holds $\forall i\in\mathcal V$. Then, for all $(\vect x(0),\vect y(0))$, there holds $\vect x(t)=\vect 0$ for all $t\geq T$ and $\lim_{t\to\infty}\vect y(t)=\vect{0}$, with $T$ from Assumption~\ref{assumption:revision_sequence}.
\end{proposition}
\begin{proof}
    Observe that if \eqref{eq:all_D_unique} holds for all players, then $\delta_i(\vect y(t))\leq0$, for all $i \in \mathcal{V}$ uniformly in $t\geq 0$. This guarantees $x_i(t+1)=0$ if $\sigma(t) = \{i\}$. Under Assumption \ref{assumption:revision_sequence}, after $T$ time-steps, there holds $\vect x(t) = \vect 0, \forall t \geq T$. Applying Lemma~\ref{lemma:unique_opinion_equilibrium} for $t\geq T$ establishes that $\lim_{t\to\infty}\vect{y} = \vect y^*$ asymptotically, while Corollary~\ref{coro:consensus} shows that $\vect{y}^* = \vect{0}$.
\end{proof}

\begin{figure}
    \centering
    \includegraphics[width=0.99\linewidth]{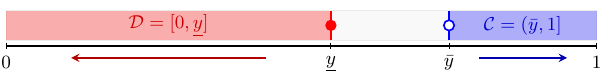}
    \caption{Regions of attraction when~\eqref{eq:all_coop} holds for all $i\in\mathcal{V}$.}
    \label{fig:region_of_attract}
\end{figure}

Next, we examine convergence when \eqref{eq:all_coop} holds for all~$i\in \mathcal{V}$, so that the all-cooperation consensus state is an equilibrium (and yet the all-defection consensus state is still an equilibrium, as noted in Theorem~\ref{theorem:equilibria}). We report a multi-stability property, in the sense that both $(\vect 0, \vect 0)$ and $(\vect 1, \vect 1)$ have regions of attraction within which convergence occurs. To this end, we first define several expressions to describe the regions of attraction. First, we define two threshold opinions as
\begin{subequations}\label{eq:y_min_max}
    \begin{align}\label{eq:y_min}
    \Bar{y} :=& \max_{j \in \mathcal{V}} \bigg\{ \frac{1}{2} + \frac{\alpha_j(1-\alpha_j)\left(1-\tfrac{r}{n}\right)}{\beta_j\lambda_j} \bigg\},\\
\label{eq:y_bar}
        \underline{y} :=& \min_{j \in \mathcal{V}} \bigg\{ \frac{1}{2} + \frac{\alpha_j(1-\alpha_j)\left(1-\tfrac{r}{n}\right)}{\beta_j\lambda_j} \bigg\},
\end{align}
\end{subequations}
from which $\underline{y}\leq \Bar{y}$, we also introduce the two disjoint sets, $\mathcal{C} := \{(\vect x, \vect y):\vect{y}\in (\Bar{y},1]^n\}$ and $\mathcal{D} := \{(\vect x, \vect y):\vect{y}\in [0,\underline{y}]^n\}$, as illustrated in Fig.~\ref{fig:region_of_attract}. The following theorem is a key result of our paper as it explicitly identifies $\mathcal C$ and $\mathcal D$ as a region of attraction to the all-cooperation and all-defection consensus states, respectively, with the proof reported in Appendix~\ref{th:attract_PROOF}.
\begin{theorem}\label{th:attract}
    Consider the coevolutionary model under Assumptions~\ref{assumption:revision_sequence} and~\ref{a:0}. Suppose that~\eqref{eq:all_coop} holds for all $i~\in~\mathcal{V}$. With $T$ in Assumption~\ref{assumption:revision_sequence}, then the following hold:
    \begin{enumerate}
        \item $(\vect x(0),\vect y(0)) \in  \mathcal{C}$ implies $(\vect x(t),\vect y(t)) \in  \mathcal{C}$, for all $t \geq 0$. Furthermore, there holds $\vect x(t)=\vect{1}$ for all $t\geq T$ and $\lim_{t\to \infty}\vect{y}(t)=\vect{1}$;
        \item $(\vect x(0),\vect y(0)) \in  \mathcal{D}$ implies $(\vect x(t),\vect y(t)) \in  \mathcal{D}$, for all $t \geq 0$. Furthermore, there holds $\vect x(t)=\vect{0}$ for all $t\geq T$, and $\lim_{t\to \infty}\vect{y}(t)=\vect{0}$.
    \end{enumerate}
\end{theorem}

\begin{figure*}
    \centering
    \begin{subfigure}{0.18\textwidth}
    \includegraphics[width=\textwidth]{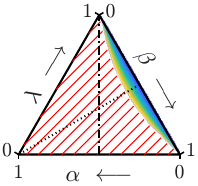}
    \caption{$r=1$}
    \label{subfig:roa_simplex_ybar_r1}
    \end{subfigure}
    \hfill
    \begin{subfigure}{0.18\textwidth}
    \includegraphics[width=\textwidth]{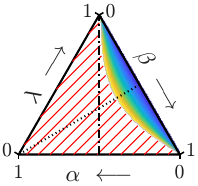}
    \caption{$r=10$}
    \label{subfig:roa_simplex_ybar_r10}
    \end{subfigure}
    \hfill
    \begin{subfigure}{0.18\textwidth}
    \includegraphics[width=\textwidth]{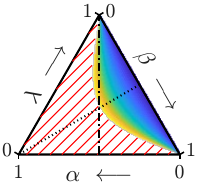}
    \caption{$r=15$}
    \label{subfig:roa_simplex_ybar_r15}
    \end{subfigure}
    \hfill
    \begin{subfigure}{0.24\textwidth}
    \includegraphics[width=\textwidth]{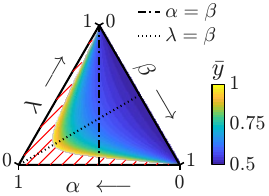}
    \caption{$r=19$}
    \label{subfig:roa_simplex_ybar_r19}
    \end{subfigure}
    \caption{Threshold $\bar{y}$ from \eqref{eq:y_min} over the simplex $\alpha+\beta+\lambda=1$, for homogeneous player parameters with $n=20$ and various~$r$. Red-hatching denotes regions where~\eqref{eq:all_D_unique} is satisfied, so the all-defection consensus state is the unique equilibrium.
    }
    \label{fig:roa1}
\end{figure*}

Theorem~\ref{th:attract} tells us that if the opinions start in $\mathcal C$ (i.e. they are all sufficiently in support of cooperation), while the initial actions can be arbitrary, then the all-cooperation consensus state is attractive. Similarly, when opinions are in $\mathcal D$ (sufficiently against cooperation), defection is attractive. Depending on parameter values, the gap between $\underline{y}$ and $\Bar{y}$ changes. For homogeneous parameters, i.e. $\alpha_i = \alpha$, $\beta_i = \beta$, and $\lambda_i = \lambda, \forall i \in \mathcal{V}$, we have $\underline{y}=\bar{y}$. 

Note, however, that the region of attraction is conservative. Our result establishes that, within $\mathcal C$ and $\mathcal D$, convergence to the identified equilibrium occurs \textit{independent of the activation sequence}. Outside of the identified regions, i.e. within the gap, or if we have some $i$ with  $y_i(0) < \underline{y}$ and some $j$ with $y_j(0) > \bar{y}$, convergence can occur to either a consensus equilibrium or to a different non-consensus equilibrium (which we explore in the sequel). Our simulations indicated that when multiple equilibria exist, the equilibrium reached can be \textit{dependent on the activation sequence}. Moreover, while our simulations suggest that convergence to an equilibrium (among possibly many) occurs for all initial conditions and model parameters and activation sequences, this has not been rigorously established. The following result offers some insight into the two regions of attraction.

\begin{proposition}\label{prop:attract}
    Suppose the condition in~\eqref{eq:all_coop} holds for all $i \in \mathcal{V}$. Then $\tfrac{1}{2} < \underline{y} \leq \bar{y} < 1$. 
\end{proposition}
\begin{proof}
    Since $\beta_i+\lambda_i=1-\alpha_i$,~\eqref{eq:all_coop} is rearranged as $\big(\alpha_i(1-\alpha_i)\big(1-\tfrac{r}{n}\big)\big)/(\beta_i\lambda_i) < \tfrac{1}{2}.$ The claim follows immediately from the definition of $\underline{y}$ and $\bar{y}$  in \eqref{eq:y_min_max}. 
\end{proof}

In other words, Proposition~\ref{prop:attract} shows that the region of attraction of the all-cooperation consensus state $\mathcal C$ has positive measure, but it is always smaller than that of the all-defection consensus state $\mathcal D$, consistent with the dilemma present in the PGG. In fact, both thresholds are always greater than $\tfrac{1}{2}$, meaning that to reach the all-cooperation consensus state, one requires initial opinions to be sufficiently in favour of cooperation. In contrast, neutral opinions always belong to the basin of attraction of the all-defection consensus state.

We now present numerical computations to help interpret and visualise the conditions in Theorems~\ref{theorem:equilibria} and~\ref{th:attract}. All plots in Fig.~\ref{fig:roa1} use homogeneous parameters, in which case the two thresholds in \eqref{eq:y_min_max} coincide. Furthermore, recall that the three parameters induce a convex combination, i.e. $\alpha+\beta+\lambda=1$. The colour plots $\bar{y}$ in~\eqref{eq:y_min}, from which convergence to the all-cooperation consensus state is ensured when all initial opinions exceed it (are in $\mathcal C$). The red-hatched regions denote parameter values satisfying \eqref{eq:all_D_unique}, indicating that the all-defection consensus state is the unique equilibrium (see Theorem~\ref{theorem:equilibria}), and Proposition~\ref{prop:defect_con} establishes global convergence.

For small $r$ (Fig.~\ref{subfig:roa_simplex_ybar_r1}), the hatching, predictably, occupies the majority of the simplex. A small coloured region is present when $\alpha$ is small, and both $\beta$ and $\lambda$ are large, reinforcing our earlier observation that these terms can offset the inherent attractiveness of defecting in the PGG. Across the four plots, the region $\bar{y}$ occupies is symmetric about the line $\lambda = \beta$, since these terms play the same role in $\bar{y}$. This shows that the self-consistency term is just as important as the opinion dynamics term for the emergence of cooperation. As $r$ increases towards~$n$ (Figs.~\ref{subfig:roa_simplex_ybar_r10}--\ref{subfig:roa_simplex_ybar_r19}), the hatched region shrinks and $\bar{y}$ falls towards $\tfrac{1}{2}$, so lower initial opinions suffice. These plots illustrate some key takeaways from the coevolutionary model. First, a large public-good incentive $r$ is essential for the possibility of convergence to the all-cooperation consensus state. Second, the joint effect of opinion sharing (large $\beta$) and desire for self-consistency (large $\lambda$) can favour the emergence of cooperation, especially if the public-good incentive takes on moderate values.

In this section, we established convergence results for the two consensus equilibria, to understand the \textit{emergence} of cooperation. Next, we explore equilibria where cooperators and defectors coexist to investigate the \textit{persistence} of cooperation.

\section{Coexistence Equilibria}\label{sec:coexistence}

The simulations in Fig.~\ref{fig:no_consensus} reveal that other equilibria may exist, in which some players cooperate and others defect. These are highly relevant to many real-world dilemmas where no consensus exists. For example, voting turnouts and social movements~\cite{waldner_dem_backslide_2018,thomas_dime_2024} highlight a diversity of action decisions. 

To this end, given the set $\mathcal{V}$, we denote by $(\mathcal{V}^D, \mathcal{V}^C)$ a partitioning of the players into two disjoint sets satisfying $\mathcal{V}^D \cap \mathcal{V}^C = \emptyset$, $\mathcal{V}^D \cup \mathcal{V}^C = \mathcal{V}$, and $\mathcal{V}^D \neq \emptyset$ and $\mathcal{V}^C \neq \emptyset$. We introduce the following definitions of \textit{coexistence}. 
\begin{definition}\label{def:partition}\rm
     Given the state $\vect{z} = (\vect{x}, \vect{y})$:
    \begin{enumerate}
        \item If there exists a partitioning of the players $(\mathcal{V}^D, \mathcal{V}^C)$ such that $x_i = 0$ for all $i \in \mathcal{V}^D$ and $x_j = 1$ for all $j \in \mathcal{V}^C$, we say that $\vect{x}$ exhibits \emph{action coexistence} with respect to the partition $(\mathcal{V}^D, \mathcal{V}^C)$.
        \item If there exists a partitioning of the players $(\mathcal{V}^D, \mathcal{V}^C)$ such that $y_i < \frac{1}{2}$ for all $i \in \mathcal{V}^D$ and $y_j > \frac{1}{2}$ for all $j \in \mathcal{V}^C$, we say that $\vect{y}$ exhibits \emph{opinion coexistence} with respect to the partition $(\mathcal{V}^D, \mathcal{V}^C)$.
        \item If there exists a partitioning of the players $(\mathcal{V}^D, \mathcal{V}^C)$ such that $\vect{x}$ and $\vect{y}$ exhibit action and opinion coexistence with respect to $(\mathcal{V}^D, \mathcal{V}^C)$, respectively, then we say that $\vect{z}$ exhibits \emph{state coexistence} with respect to the partition $(\mathcal{V}^D, \mathcal{V}^C)$.
        \item The state $\vect{z}^*$ is a \emph{coexistence equilibrium} if it exhibits state coexistence and is an equilibrium of \eqref{eq:update_no_prej}.
    \end{enumerate}
\end{definition}
Briefly, a state exhibits coexistence if the population is split into two clusters, with players in the same cluster taking the same action and players in different clusters taking different actions. At the same time, the opinions of players within the same cluster are aligned with their actions, though $y_i$ need not be equal to $0$ or $1$.

\subsection{Existence and Convergence Results}

We now present sufficient conditions for coexistence equilibria to exist, and identify regions of attraction. We do so under the following simplifying assumption.
\begin{assumption}\label{a:homogenous}
    Parameters are homogeneous, $\alpha_i = \alpha \in (0,1)$, $\beta_i = \beta \in (0,1)$, and $\lambda_i = \lambda \in (0,1)$, $\forall i \in \mathcal{V}$.
\end{assumption}

For this purpose, we define the following expressions for a given partition $(\mathcal{V}^D,\mathcal{V}^C)$:
\begin{equation*}
    \begin{aligned}
    \underline{d}_C &:= \min_{i \in \mathcal{V}^C} \sum\nolimits_{j \in \mathcal{V}^C} w_{ij}, 
    &
    \Bar{d}_C &:= \max_{i \in \mathcal{V}^C} \sum\nolimits_{j \in \mathcal{V}^C} w_{ij}, \\
    \underline{d}_D &:= \min_{i \in \mathcal{V}^D} \sum\nolimits_{j \in \mathcal{V}^D} w_{ij}, 
    &
    \Bar{d}_D &:= \max_{i \in \mathcal{V}^D} \sum\nolimits_{j \in \mathcal{V}^D} w_{ij},
    \end{aligned}
\end{equation*}
which, roughly speaking, captures the maximum and minimum intra-cluster influence in the opinion dynamics. The following is our first key coexistence result, with the proof provided in Appendix~\ref{th:coexist1_PROOF}.

\begin{theorem}\label{th:coexist1}
    Consider the coevolutionary model under Assumptions~\ref{a:0}--\ref{a:homogenous}. Suppose there exists a partitioning of players $(\mathcal{V}^D,\mathcal{V}^C)$ such that:
    \begin{subequations}
    \begin{equation}\label{eq:coexist_cond1}
        \lambda > \max\left\{\lvert\beta(\bar{d}_D - \underline{d}_C)\rvert, \lvert\beta(\bar{d}_C-\underline{d}_D)\rvert\right\}
    \end{equation}
    and
    \begin{align}
           & \frac{\beta \lambda^2(1-\underline{d}_D)}{\beta(1-\bar{d}_C)+\lambda}
            < 2\alpha(1-\alpha)\left(1-\frac{r}{n}\right)\notag \\
            &\qquad< \frac{\beta\lambda\big(\beta(\underline{d}_C-\bar{d}_D)+\lambda(2\underline{d}_C-1)\big)}{\beta(2-\underline{d}_C-\bar{d}_D)+\lambda}.\label{eq:coexist_cond3}
    \end{align}
    \end{subequations}
    Then, the coevolutionary model has a coexistence equilibrium $\vect{z}^*$ with respect to the partitioning $(\mathcal{V}^D,\mathcal{V}^C)$.
\end{theorem}

Theorem~\ref{th:coexist1} provides easy-to-verify conditions for a coexistence equilibrium $\vect{z}^*$ to exist, if we are given the partitioning $(\mathcal{V}^D,\mathcal{V}^C)$. However, this result concerns only existence and offers no insight into stability or convergence. Next, we provide an alternative sufficient condition that allows us to establish not only the existence of a coexistence equilibrium but also the existence of a region of attraction. We introduce the following assumption.
\begin{assumption}\label{assm:coexistence_IC}
    There exists a partitioning $(\mathcal{V}^D,\mathcal{V}^C)$ and $\theta \in (0,\frac{1}{2})$ such that $x_i(0) = 1$, $y_i(0) \in (\frac{1}{2}+\theta,1]$ for $i\in \mathcal V^C$ and $x_k(0) = 0$, $y_k(0) \in [0,\frac{1}{2}-\theta)$ for $k\in \mathcal V^D$.
\end{assumption}

Essentially, the parameter $\theta$ can be thought of as a buffer around $y=\tfrac{1}{2}$, splitting the opinions of players in $\mathcal V^D$ and $\mathcal V^C$. A larger $\theta$ corresponds to the two clusters holding opinions more strongly aligned with their own actions. Assumption~\ref{assm:coexistence_IC} puts the system into an initial state of coexistence with respect to $(\mathcal{V}^D,\mathcal{V}^C)$. Now, we show that these initial conditions define a positive invariant set, resulting in convergence to a coexistence equilibrium. The proof is provided in Appendix~\ref{th:coexist2_PROOF}.

\begin{theorem}\label{th:coexist2}
    Consider the coevolutionary model under Assumptions~\ref{assumption:revision_sequence}--\ref{assm:coexistence_IC}. 
    Suppose that
    \begin{subequations}\label{eq:coexist_th_cond}
    \begin{align}
        \displaystyle\sum\nolimits_{p\in \mathcal{V}^C} w_{ip} > \max\left\{ \frac{\beta\lambda+2\alpha(1-\alpha)(1-\frac{r}{n})}{\beta\lambda(1+2\theta)},\right.\nonumber\\
        \quad\quad \left. 1 - \dfrac{\lambda}{\beta} \left( \dfrac{1-2\theta}{1+2\theta} \right) \right\}, \quad \forall i \in \mathcal{V}^C \label{eq:coexist_th_cond_1}\\[10pt]
        \displaystyle\sum\nolimits_{q\in \mathcal{V}^D} w_{kq} > \max\left\{ \frac{\beta\lambda-2\alpha(1-\alpha)(1-\frac{r}{n})}{\beta\lambda(1+2\theta)},\right.\nonumber\\
        \quad\quad \left. 1 - \dfrac{\lambda}{\beta} \left( \dfrac{1-2\theta}{1+2\theta} \right) \right\}, \quad \forall k \in \mathcal{V}^D.\label{eq:coexist_th_cond_2}
    \end{align}
    \end{subequations}
    Then, $\vect{z}(t)$ exhibits coexistence with respect to $(\mathcal{V}^D,\mathcal{V}^C)$ for all $t\geq0$, and $\lim_{t\to\infty}\vect{z}(t)=\vect{z}^*$, where $\vect{z}^*$ is the unique coexistence equilibrium with respect to $(\mathcal{V}^D,\mathcal{V}^C)$.
\end{theorem}

Having presented the main theoretical results, we now discuss some of their implications. Theorems~\ref{th:coexist1} and~\ref{th:coexist2} highlight that, for a coexistence equilibrium to exist, players should give sufficient weight to self-consistency (namely, $\lambda$ should be sufficiently large). First, from Theorem~\ref{th:coexist1} we note  that~\eqref{eq:coexist_cond1} automatically holds when $\lambda>\beta$. This intuitively makes sense: players require greater focus on the self-consistency term to ensure their action and opinion remain aligned. Second, from Theorem~\ref{th:coexist2}, we observe that a smaller ratio of $\frac{\lambda}{\beta}$ increases the second term, reinforcing the key role of self-consistency in the emergence of coexistence equilibria and the persistence of cooperation. 

Our next observation concerns the connectivity requirement for the clusters. For Theorem~\ref{th:coexist1}, both the lower and upper bounds of~\eqref{eq:coexist_cond3} highlight important aspects in establishing coexistence. The lower bound ensures that players in $\mathcal{V}^D$ are defecting. To satisfy the lower bound, the parameters associated with the PGG and the intra-group influence $\underline{d}_D$ need to be large enough. Players in $\mathcal{V}^D$ are less likely to defect if there is a strong intra-group relationship among the cooperators $\Bar{d}_C$, which makes the denominator smaller and increases the lower bound. Next, the upper bound of~\eqref{eq:coexist_cond3} ensures players in $\mathcal V^C$ cooperate. Observe that the upper bound is positive if the numerator is positive, which is satisfied if $\underline{d}_C>\bar{d}_D$ and $\underline{d}_C>\frac{1}{2}$. In other words, cooperators must not only be sufficiently connected ($\underline{d}_C>\tfrac{1}{2}$), but the weakest intra-cluster influence among the cooperators in $\mathcal V^C$ must exceed the strongest intra-cluster influence among the defectors in $\mathcal V^D$, viz. \mbox{$\underline{d}_C>\bar{d}_D$}. For Theorem~\ref{th:coexist2}, observe that the only difference between the two conditions in~\eqref{eq:coexist_th_cond} is the addition versus the subtraction of a summand in the numerator of the first element, involving the parameters associated with the PGG. This tells us that the connectivity requirement for the cooperators is always at least as large as that of the defectors, with equality when the second element is larger. As $r$ increases, this connectivity requirement becomes easier to satisfy for the cooperators and more difficult for the defectors. The observed asymmetry around the conditions in~\eqref{eq:coexist_th_cond} differs from the coordination game setting of~\cite{aghbolagh_coevolutionary_2023}. Namely, the equivalent conditions for coexistence in \cite{aghbolagh_coevolutionary_2023} were identical for coexistence in $\mathcal V^D$ and $\mathcal V^C$; this difference highlights the fundamental asymmetry of the social dilemma.



\subsection{Exploring Persistence Through Simulations}

Theorems~\ref{th:coexist1} and~\ref{th:coexist2} show that cooperation can persist in the presence of defection, under certain conditions on the model parameters and network connectivity. Empirical measures of social cohesion in Australia have declined over the past decade and are significantly lower among disadvantaged groups~\cite{odonnell_aus_social_cohesion_2025}. Taken together with the results of Theorems~\ref{th:coexist1} and~\ref{th:coexist2}, this suggests that disadvantaged groups may be among those whose connectivity to cooperation-focused groups may be low enough for cooperation to cease.

Australia's weakening social cohesion~\cite{odonnell_aus_social_cohesion_2025} is part of a broader global pattern. Cooperation is being eroded in many societies through deliberate and non-deliberate means, e.g. democratic backsliding~\cite{waldner_dem_backslide_2018} and coordinated influence operations~\cite{draper_influence_2022}. We now investigate the persistence of cooperation using Monte Carlo simulations to determine how parameters associated with the social dilemma, rather than social influence alone, can encourage cooperation. These simulations aim to add additional insight to the results of Theorems~\ref{th:coexist1} and~\ref{th:coexist2} by relaxing Assumptions~\ref{a:homogenous} and~\ref{assm:coexistence_IC}, and to characterise the scenarios that arise when coexistence does not persist, such as spillover and consensus.


\begin{figure}
    \centering
    \begin{subfigure}[b]{0.235\textwidth}
        \centering
        \includegraphics[width=\textwidth]{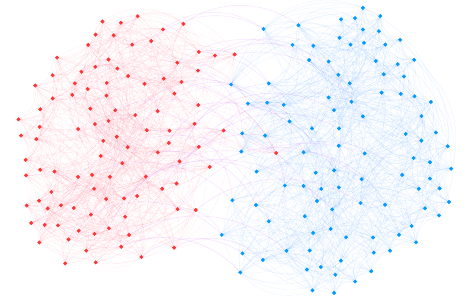}
        \caption{Initial state.}
        \label{subfig:coex_initial}
    \end{subfigure}
    \hfill
    \begin{subfigure}[b]{0.235\textwidth}
        \centering
        \includegraphics[width=\textwidth]{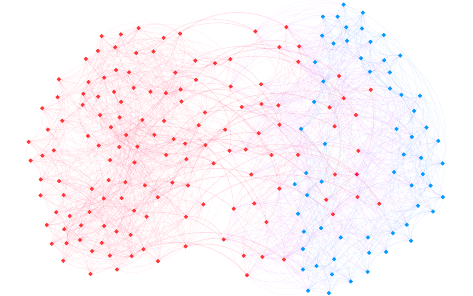}
        \caption{Final state.}
        \label{subfig:coex_example}
    \end{subfigure}
    \caption{Example network for $n=200$ players. Node colour shows the player's action (blue: cooperator, red: defector); edge colour shows the connected pair (blue: two cooperators, red: two defectors, purple: one of each).}
    \label{fig:coex_networks}
\end{figure}

We consider $n=200$ players divided into two partitions $\mathcal{V}^D = \{1, \dots, 100\}$ and $\mathcal{V}^C = \{101, \dots, 200\}$ interacting on an undirected graph $\mathcal{G}=(\mathcal{V},\mathcal{E},\mat{W})$ shaped like a barbell, similar to Ref.~\cite{dandekar_island_network_2013}. First, we generate two disjoint graphs (one for each partition) using the Watts--Strogatz network model, with each node having $10$ initial neighbours and a rewiring probability of $p = 0.2$. The two graphs are then connected by $m=50$ bridges between distinct pairs of nodes (one from each partition), selected uniformly at random without replacement. To define the influence matrix $\mat{W}$, we introduce a parameter $f\in(0,1)$ that captures the relative strength of intra- versus inter-cluster influence in the network and can be thought of as a representation of the sociological concept of homophily, whereby people are more likely to interact and form links with other like-minded people. Thus, 
\begin{equation*}
    w_{ij} = \left\{
    \begin{array}{ll}
    \min \big\{\frac{e_{ij}}{h_i}, \frac{e_{ij}}{h_j}\big\} & \text{if } i \neq j,
    \\
    1 - \sum_{j\in \mathcal{V} \setminus \{i\}} w_{ij} & \text{if } i=j,
    \end{array}\right.
\end{equation*}
where $e_{ij}=f$ if $(i,j)\in\mathcal{E}$ and $i,j$ belong to the same partition, $e_{ij}=1-f$ if $(i,j)\in\mathcal{E}$ and $i,j$ belong to different partitions, and $e_{ij}=0$ otherwise, and $h_i = \sum_{j \in \mathcal{V}\setminus\{i\}} e_{ij}$. This ensures that $\mat W$ is doubly-stochastic. When $f = 0.5$, $\mat{W}$ coincides with the Metropolis random walk weights. For $f > 0.5$, players place greater weight on peers within their group, and for $f < 0.5$, influence shifts toward members of the other group.

An example of the network obtained from our setup is shown in Fig.~\ref{subfig:coex_initial}. We set $\alpha_i = 0.05, \beta_i=0.75, \lambda_i=0.2, \forall i \in \mathcal{V}^D$ and $\alpha_i = 0.05, \beta_i=0.2, \lambda_i=0.75, \forall i \in \mathcal{V}^C$. This setting allows players in $\mathcal{V}^D$ and $\mathcal{V}^C$ to place greater emphasis on the opinion dynamics and self-consistency payoff terms, respectively. The players' initial actions match the group they belong to, i.e. $x_i=0,\forall i \in \mathcal{V}^D$ and $x_j=1,\forall j \in \mathcal{V}^C$. Similarly, we sample the initial opinions for each partition from two beta distributions~\cite{mcdonald_beta_1995}. The spread of initial opinions for players in $\mathcal{V}^D$ and $\mathcal V^C$ peaked at $y_i=0.4$  and $y_i = 0.8$, respectively. The overall spread of initial opinions has a mean and variance of $0.6$ and $0.045$, respectively. The revision sequence follows that of Section~\ref{sec:num_simulations}, so each simulation runs for $\tau=2000$ timesteps.
We perform a parameter sweep over $r$ and $f$. We sweep the public-good incentive $r \in (1, 199]$ and the parameter $f \in (0,1)$, each on a grid of $200$ evenly spaced values. For each parameter setting, we run $50$ replication simulations, with both the network structure and the revision sequence randomised independently in each run. 

\begin{figure}
    \centering
    \begin{subfigure}{0.23\textwidth}
    \includegraphics[width=\textwidth]{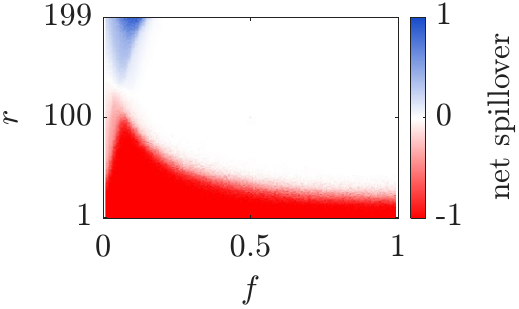}
    \caption{Net spillover metric, $N$.}
    \label{subfig:net_spillover}
    \end{subfigure}
    \hfill
    \begin{subfigure}{0.23\textwidth}
    \includegraphics[width=\textwidth]{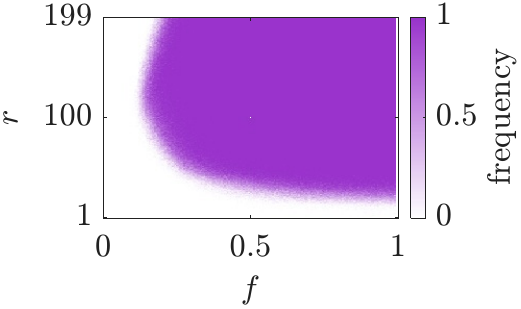}
    \caption{Coexistence persistence.}
    \label{subfig:coex_freq}
    \end{subfigure}
    \caption{Contour plots illustrating the relationship between $f$, varied over $(0,1)$, and $r$, varied over $(1,199]$, and the persistence of coexistence. Panel (a) shows the net spillover metric, $N$, while panel (b) shows the fraction of simulations in which coexistence persists.}
    \label{fig:coex_heatmap_hetero}
\end{figure}

We are interested in three scenarios: 1) when the initial coexistence persists into an equilibrium; 2) when players in $\mathcal{V}^D$ eventually cooperate; and 3) when players in $\mathcal{V}^C$ eventually defect. To measure these, we define $S_{D\to C}$ as \textit{cooperation spillover}, the fraction of players originally defecting who, by time $\tau$, choose to cooperate and $S_{C\to D}$ as \textit{defection spillover}, the fraction of players originally cooperating who, by time $\tau$, choose to defect. For both metrics, $0$ corresponds to coexistence with respect to the initial $(\mathcal V^D, \mathcal V^C$ partition (no spillover) and $1$ corresponds to a complete reversal of the group's original stance. Next we define \textit{net spillover} as $N=S_{D\to C} - S_{C\to D},\ N\in [-1,1]$. Thus, $N>0$ indicates cooperation spilling over into $\mathcal{V}^D$ is more prevalent than defection spilling into $\mathcal V^C$, while $N<0$ indicates the opposite, and $N=0$ represents either a balanced spillover into both groups \textit{or} coexistence. We also track the fraction of simulations in which coexistence persists, i.e. the partitioning with respect to the initial conditions is preserved. We then plot the average net spillover in Fig.~\ref{subfig:net_spillover} and the fraction of simulations in which coexistence persists in Fig.~\ref{subfig:coex_freq} across the $50$ replications.


The results are shown in Fig.~\ref{fig:coex_heatmap_hetero}. From Fig.~\ref{subfig:coex_freq}, we observe that for most parameter settings, coexistence is preserved and cooperation persists. However, from Fig.~\ref{subfig:net_spillover}, we see that once defectors penetrate the cooperators, defection spreads easily; the red strip across all $f$ values when $r<20$ suggests that defection can spread when the public-good incentive is poor, independent of $f$. The top-left corner of Fig.~\ref{subfig:net_spillover}, i.e. high $r$ and low $f$ (strong inter-group influence), shows that cooperation can spread, resulting in the all-cooperation consensus state in some instances. These observations reinforce our claim that cooperation can emerge through the interplay between the opinion-sharing mechanism and the public-good incentive. Considering the PGG alone, the only NE is all-defection, irrespective of the public-good incentive. This highlights the importance of the opinion-sharing mechanism in facilitating the emergence and persistence of cooperation. Nonetheless, opinion-sharing alone cannot sustain cooperation if the public-good incentive is small. 

An exemplar simulation is shown in Fig.~\ref{subfig:coex_example}, with the network structure from Fig.~\ref{subfig:coex_initial} after $\tau$ time steps, and parameter settings $f=0.10$ and $r=100$. Here, $62$ players are cooperating and $138$ players are defecting, representing partial defection spillover which, compared to the full defection spillover (bright red), is less common. The majority of cooperators who were originally connected to defectors have defected, while cooperation has persisted on the fringes of the cluster. This result is consistent with Nowak's seminal insight that cooperators can persist by forming clusters~\cite{nowak_cooperation_2006,nowak1992evolutionary}. However, Fig.~\ref{subfig:net_spillover} adds important nuance to that observation: in the coevolutionary model, cooperators may persist in clusters only if the public-good incentive is sufficiently high. 

\section{Conclusion}\label{sec:conclusion}

We introduced a mathematical model for the coevolution of actions and opinions in social dilemmas. We performed rigorous analysis of the model, focusing on consensus and coexistence equilibria and their convergence properties. We also extended our understanding through numerical simulations to explore more complex coexistence scenarios. Thematically, we observed that while opinions and self-consistency are driving forces for promoting cooperation, there must also be sufficient connectivity among cooperators and a large public-good incentive.

This paper has illustrated the diverse social phenomena our model can describe, along with several directions for future work. One key direction is to establish conditions for unpopular norms and pluralistic ignorance, whereby there is a misalignment between the actions and opinions of many players. The PGG implementation should be extended from the simple linear case, e.g. to incorporate a spatial PGG or a threshold function, whereby enough players must contribute before any payoff is provided. 
Finally, empirical validation of this model, e.g. through survey-based/data-informed estimates of various model parameters, is an important step toward enabling the practical use of this modelling framework in the real-world scenarios that motivated its development.

\bibliographystyle{plain} 
\bibliography{ref} 

\appendix

\section{Proofs}

\subsection{Proof of Lemma~\ref{lemma:unique_opinion_equilibrium}}\label{lemma:unique_opinion_equilibrium_PROOF}
    Consider a fixed action vector $\vect{x}^*$.  Rearranging \eqref{eq:update_no_prej_y} using $y_i(t+1) = y_i(t) = y_i^*$ reveals that if $\vect{y}^*$ is an equilibrium, then each entry must satisfy
    \begin{equation}\label{eq:unique_eq_player_i}
        y_i^* + \tfrac{\lambda_i}{\beta_i}y_i^* - \sum\nolimits_{j\in\mathcal{V}}w_{ij}y^*_j = \tfrac{\lambda_i}{\beta_i} x_i^*.
    \end{equation}
    Let us define $\mat{\Lambda} = \diag(\lambda_i/\beta_i)$, and then rewrite~\eqref{eq:unique_eq_player_i} in matrix form as $(\mat{\Lambda} + \mat{I} - \mat{W})\vect{y}^* = \mat{\Lambda}\vect{x}^*$, or \begin{equation}\label{eq:unique_eq_y}
        \vect{y}^* = (\mat{\Lambda} + \mat{I} - \mat{W})^{-1}\mat{\Lambda}\vect{x}^*.
    \end{equation}
    Note that $\mat{W}$ is a non-negative row-stochastic matrix, so $\mat{\Lambda} + \mat{I} - \mat{W}$ is a symmetric positive definite and non-singular $M$-matrix~\cite[Theorem~4.31]{qu2009cooperative_book}. Thus,~\eqref{eq:unique_eq_y} admits a unique solution.
    
Then, we can conveniently re-arrange \eqref{eq:update_no_prej_y} as
    \begin{equation}\label{eq:l2_fj}
        y_i(t+1) = c_i\sum\nolimits_{j\in \mathcal{V}}w_{ij}y_j(t) +(1-c_i)x_i^*,     
    \end{equation}
with $c_i:=\frac{\beta_i}{\beta_i+\lambda_i}\in(0,1)$ from Assumption~\ref{a:0}. We now prove convergence using a contraction argument. 

First, we define the error vector $\vect e(t):=\vect y(t)-\vect{y^*}$, with the latter from \eqref{eq:unique_eq_y}. From \eqref{eq:l2_fj}, we get\begin{equation}\label{eq:error_change}
    e_i(t+1)=\left\{
    \begin{array}{ll}
    c_i\sum\nolimits_{j\in \mathcal{V}}w_{ij}e_j(t)&\text{if }\sigma(t)=\{i\},\\
    e_i(t)&\text{if }\sigma(t)\neq \{i\}.
    \end{array}\right.
\end{equation}
Consider $\|\vect e(t)\|_\infty=\max_{i\in\mathcal V}|e_i(t)|$. From \eqref{eq:error_change}, if player~$i$ is active at time $t$, then
\begin{align}    
    |e_i(t+1)|&=\big|c_i\sum\nolimits_{j\in \mathcal{V}}w_{ij}e_j(t)\big|\leq {\bar c}\sum\nolimits_{j\in \mathcal{V}}w_{ij}|e_j(t)| \notag\\
    &\leq {\bar c}\sum\nolimits_{j\in \mathcal{V}}w_{ij}\|\vect e(t)\|_\infty = {\bar c}\|\vect e(t)\|_\infty,\label{eq:bound_ei}
    \end{align}
where ${\bar c}:=\max_{j\in\mathcal V}c_i<1$. Clearly, if  $i$ is inactive, then $|e_i(t+1)|=|e_i(t)|\leq \|\vect e(t)\|_\infty$. Hence, it necessarily holds true that $\|\vect e(t+1)\|_\infty\leq \|\vect e(t)\|_\infty$, i.e. the $\infty$-norm of the error vector is non-increasing.

Consider an arbitrary interval $[s,s+T]$. For every $i\in\mathcal V$, $\tau_i:=\max\{t\in[s,s+T]:\sigma(t)=i\}$ denotes their last activation time within the interval. Assumption~\ref{assumption:revision_sequence} guarantees that $\tau_i$ exists. Combining  \eqref{eq:bound_ei} and the fact that $\|\vect e(t)\|_\infty$ is non-increasing, we  bound
\begin{equation*}
     |e_i(s+T+1)|=|e_i(\tau_i+1)|\leq {\bar c}\|\vect e(\tau_i)\|_\infty\leq {\bar c}\|\vect e(s)\|_\infty.
\end{equation*}
Since this holds for all players, we conclude
\begin{equation*}
\|\vect e(s+T+1)\|_\infty =\max_{i\in\mathcal V}|e_i(s+T+1)|\leq {\bar c}\|\vect e(s)\|_\infty,
\end{equation*}
which applied recursively yields $\|\vect e(k(T+1))\|_\infty\leq {\bar c}^{\, k}\|\vect e(0)\|_\infty$. Since $\bar c<1$, then $\bar{c}^{\, k} \to 0$ as $k\to \infty$. Hence, $\lim_{t\to\infty}\|\vect e(t)\|_\infty=0$, yielding convergence. \qed

\subsection{Proof of Theorem~\ref{theorem:equilibria}}\label{theorem:equilibria_PROOF}
    To prove the all-defection consensus state is always an equilibrium, we show that at an equilibrium $\vect z^* = (\vect x^*,\vect y^*)$, it is always true that i) $\vect x^* = \vect 0 \Rightarrow \vect y^* = \vect 0$, and ii) $\vect y^* = \vect 0 \Rightarrow \vect x^* = \vect 0$. The first part is immediate from Corollary~\ref{coro:consensus}. For the second, when $\vect y^* = \vect 0$, \eqref{eq:discriminant} reads
    \begin{equation*}
        \delta_i(\vect 0) = \alpha_i\big(\tfrac{r}{n}-1\big) - \tfrac{\beta_i\lambda_i}{2(\beta_i+\lambda_i)} < 0
    \end{equation*}  
    because $r<n$. Thus, $x_i^* = 0$ for all $i\in \mathcal{V}$, and $\vect z^* = (\vect 0,\vect 0)$ is always an equilibrium of the model.

    Also, if \eqref{eq:all_D_unique} holds
    then $\delta_i(\vect y^*) \leq 0$ holds independent of $\vect y^*$, making $x_i^*=0$ the best response always. Combining this and the result above, we conclude that    
    $\vect z^*=(\vect 0,\vect 0)$ is the unique equilibrium when~\eqref{eq:all_D_unique} holds, $\forall i \in \mathcal{V}$. 

    To prove the all-cooperation consensus state is an equilibrium we show that at an equilibrium $\vect z^* = (\vect x^*,\vect y^*)$, i) $\vect x^* = \vect 1 \Rightarrow \vect y^* = \vect 1$, and ii) $\vect y^* = \vect 1 \Rightarrow \vect x^* = \vect 1$. The first part is obtained from Corollary~\ref{coro:consensus}. For the second part, observe that under the hypothesis $\vect y^* = \vect 1$, \eqref{eq:discriminant} reads
    \begin{equation}\label{eq:02}
        \delta_i(\vect 1) = \alpha_i\big(\tfrac{r}{n}-1\big) + \tfrac{\beta_i\lambda_i}{2(\beta_i+\lambda_i)}.
    \end{equation} 
    For player~$i$ to cooperate, $\delta_i(\vect y^*)>0$. Imposing strict positivity to \eqref{eq:02} yields \eqref{eq:all_coop}. If \eqref{eq:all_coop} holds for all $i \in \mathcal{V}$ then the all-cooperation consensus state is an equilibrium.\qed

\subsection{Proof of Theorem~\ref{th:attract}}\label{th:attract_PROOF}
    We show that the set $\mathcal{C}$ is positively invariant using induction on~$t$. By hypothesis, the base case $(\vect x(0),\vect y(0)) \in  \mathcal{C}$ holds. For the inductive case, we assume $(\vect x(t),\vect y(t)) \in  \mathcal{C}$ for some arbitrary $t \geq 0$ and aim to show $(\vect x(t+1),\vect y(t+1)) \in  \mathcal{C}$. Since this should hold for any activation sequence, this is equivalent to show that, for any~$i\in\mathcal V$, there holds $\delta_i(\vect{y}(t))>0$ and $y_i(t+1)\geq \Bar{y}$. For any $i\in\mathcal V$,  $\delta_i(\vect{y}(t))>0$ is equivalent to:
    \begin{equation}\label{eq:delta_coop}
         \alpha_i\big( \tfrac{r}{n}-1 \big) + \tfrac{\beta_i\lambda_i}{\beta_i+\lambda_i}\big(\sum\nolimits_{j \in \mathcal{V}}w_{ij}y_j(t)-\tfrac{1}{2}\big)>0.
    \end{equation}
    Define $y_{\min}(t) :=  \min_{j \in \mathcal{V}} y_j(t)$, then we bound $y_j(t)\geq y_{\min}(t)$ for all $j\in\mathcal V$, and observe that \eqref{eq:delta_coop} holds if
    \begin{equation}\label{eq:y_min_coop}
        \alpha_i\big( \tfrac{r}{n}-1 \big) + \tfrac{\beta_i\lambda_i}{\beta_i+\lambda_i}\big(y_{\min}(t)-\tfrac{1}{2}\big)>0.
    \end{equation}
    We now verify that the condition in \eqref{eq:y_min} implies that the inequality in \eqref{eq:y_min_coop} will hold if $y_i(t) \in \mathcal{C}$. To this end, note that \eqref{eq:y_min_coop} can be rearranged as: 
    \begin{equation}\label{eq:y_min_coop1}
        y_{\min}(t) > \tfrac{1}{2} + \tfrac{\alpha_i(1-\alpha_i)\left(1-\tfrac{r}{n}\right)}{\beta_i\lambda_i}.
    \end{equation}
    By hypothesis, $y_{\min}(t) > \Bar{y}$. From the definition of $\Bar{y}$ in \eqref{eq:y_min}, it follows that \eqref{eq:y_min_coop1} holds for any~$i$. Consequently, Eqs.~(\ref{eq:delta_coop}--\ref{eq:y_min_coop1}) will be satisfied, and $\delta_i(\vect{y}(t))>0$.

    We now show $y_i(t+1) > \Bar{y}$. We consider two cases: either player~$i$ is inactive at time-step~$t$, i.e.\ $\sigma(t) \neq \{i\}$, or player~$i$ is active at time-step~$t$, i.e.\ $\sigma(t) = \{i\}$. In the former case, by definition, $y_i(t+1) = y_i(t) > \Bar{y}$, so the claim holds. For the latter case, we have established that  $\delta_i(\vect{y}(t)) > 0$, and thus $x_i(t+1) = 1$. From \eqref{eq:update_no_prej_y} it follows
    \begin{equation*}
        y_i(t+1)=\tfrac{\beta_i\sum_{j\in\mathcal{V}}w_{ij}y_j(t) + \lambda_i}{\beta_i + \lambda_i} > \tfrac{\beta_i \Bar{y} + \lambda_i}{\beta_i +\lambda_i}> \Bar{y}, 
    \end{equation*}
    where the first inequality comes from the fact that $\sum_{j \in \mathcal{V}}w_{ij}y_j(t) \geq y_{\min}(t) > \Bar{y}$ and the second from $\Bar{y}<1$. 
    Hence, $y_i(t+1) > \Bar{y}$. It follows that if $(\vect x(t), \vect y(t))\in\mathcal C$, then $(\vect x(t+1), \vect y(t+1))\in\mathcal C$, for all $t$.

    We now show the player's actions converge in a finite number of time-steps. In Eqs.~(\ref{eq:delta_coop})--(\ref{eq:y_min_coop1}), we concluded that all players will have $\delta_i(\vect{y}(t))>0$. In other words, for player~$i$ that is active at time-step $t$, their best-response action will be $x_i(t+1)=1$, irrespective of~$t$. Under Assumption~\ref{assumption:revision_sequence}, there holds $\vect{x}(t)=\vect{1}$, for all $t \geq T$.

    Given the action vector will remain fixed as $\vect{x}(t)=\vect{1}$, for all $t \geq T$, Lemma~\ref{lemma:unique_opinion_equilibrium} ensures that $\lim_{t\to \infty}\vect{y}=\vect{y}^*$ asymptotically and Corollary~\ref{coro:consensus} indicates that $\vect{y}^*=\vect{1}$. Thus, the system will converge to the all-cooperation consensus state. The proof of convergence to the all-defection consensus state when initial conditions are in $\mathcal{D}$ follows the same steps, replacing $\Bar{y}$ and $y_{\min}(t)$ with $\underline{y}$ and $y_{\max}(t):=\max_{j \in \mathcal{V}} y_j(t)$, respectively, and reversing the signs of the inequalities. \qed

\subsection{Proof of Theorem~\ref{th:coexist1}}\label{th:coexist1_PROOF}
We define
  $y^C_m := \min\nolimits_{j \in \mathcal{V}^C}y_j^*$, 
    $y^C_M := \max\nolimits_{j \in \mathcal{V}^C}y_j^*$, 
   $ y^D_m := \min\nolimits_{i \in \mathcal{V}^D}y_i^*$, and 
    $y^D_M := \max\nolimits_{i \in \mathcal{V}^D}y_i^*$,
where $\vect{y}^*$ is the equilibrium opinion vector if $\vect{x}^*$ is fixed, see Lemma~\ref{lemma:unique_opinion_equilibrium}.

The proof consists of two parts. First, we operate under the hypothesis that~$\vect{x}^*$ is an equilibrium action vector exhibiting coexistence with respect to (w.r.t) the partition~$(\mathcal V^D, \mathcal V^C)$. Under this hypothesis, we show \eqref{eq:coexist_cond1} implies that the corresponding unique opinion equilibrium vector $\vect y^*$ also exhibits coexistence w.r.t. $(\mathcal V^D, \mathcal V^C)$. Second, we show that, with the given $\vect y^*$, the condition in \eqref{eq:coexist_cond3} implies that $\vect x^*$ is indeed an equilibrium vector. 

\textit{Part 1}: Suppose that $\vect x^*$ is an equilibrium action vector such that $x_i^* = 1$ for $i\in \mathcal V^C$ and $x_j^* = 0$ for $j\in \mathcal V^D$. 
From~\eqref{eq:update_no_prej} the opinion update at an equilibrium $\vect{z}^*$ is
\begin{equation}\label{eq:op_update_partition}
    y_i^* = \tfrac{\beta \left(\sum_{j\in\mathcal{V^D}}w_{ij}y_j^* + \sum_{k\in \mathcal{V^C}}w_{ik}y_k^* \right) + \lambda s_i(\delta_i(\vect{y}^*))}{\beta + \lambda}.
\end{equation} 
We will aim to prove that \eqref{eq:coexist_cond1} (along with the given $\vect x^*$) implies that $y_m^C > \frac{1}{2}$ and $y_M^D < \frac{1}{2}$. 
From \eqref{eq:op_update_partition}, we obtain the following bounds
\begin{subequations}
    \begin{align}
        y^C_m & \geq \tfrac{\beta \left(\underline{d}_C y^C_m + (1-\underline{d}_C)y^D_m \right) + \lambda}{\beta + \lambda}\,, \text{ if } y_m^C > y_m^D, \label{eq:y_m^C_case1} \\
        y^C_m & \geq \tfrac{\beta \left(\bar{d}_C y^C_m + (1-\bar{d}_C)y^D_m \right) + \lambda}{\beta + \lambda}\,, \text{ if } y_m^C < y_m^D. \label{eq:y_m^C_case2}
    \end{align}
\end{subequations}
This can be established from the fact that $\underline{d}_C y^C_m + (1-\underline{d}_C)y^D_m < \bar{d}_C y^C_m + (1-\bar{d}_C)y^D_m$ if $y_m^C > y_m^D$. One can similarly obtain the following bounds:
\begin{subequations}
    \begin{align}
        y^D_m & \geq \tfrac{\beta \left(\Bar{d}_D y^D_m + (1-\Bar{d}_D)y^C_m \right)}{\beta + \lambda}\,, \text{ if } y_m^C > y_m^D, \label{eq:y_m^D_case1} \\
        y^D_m & \geq \tfrac{\beta \left(\underline{d}_D y^D_m + (1-\underline{d}_D)y^C_m \right)}{\beta + \lambda}\,, \text{ if } y_m^C < y_m^D, \label{eq:y_m^D_case2}\\
        y^C_M & \leq \tfrac{\beta \left(\Bar{d}_C y^C_M + (1-\Bar{d}_C)y^D_M \right) + \lambda}{\beta + \lambda}\,, \text{ if } y_M^C > y_M^D, \label{eq:y_M^C_case1} \\
        y^C_M & \leq \tfrac{\beta \left(\underline{d}_C y^C_M + (1-\underline{d}_C)y^D_M \right) + \lambda}{\beta + \lambda}\,, \text{ if } y_M^C < y_M^D, \label{eq:y_M^C_case2}\\
        y^D_M & \leq \tfrac{\beta \left(\underline{d}_D y^D_M + (1-\underline{d}_D)y^C_M \right)}{\beta + \lambda}\,, \text{ if } y_M^C > y_M^D, \label{eq:y_M^D_case1} \\
        y^D_M & \leq \tfrac{\beta \left(\Bar{d}_D y^D_M + (1-\Bar{d}_D)y^C_M \right)}{\beta + \lambda}\,, \text{ if } y_M^C < y_M^D.\label{eq:y_M^D_case2}
    \end{align}
\end{subequations}
There are four cases that we need to analyse separately, due to the different bounds given above: 1) $y_m^D < y_m^C$ and $y_M^D < y_M^C$; 2) $y_m^D > y_m^C$ and $y_M^D < y_M^C$; 3) $y_m^D < y_m^C$ and $y_M^D > y_M^C$; 4) $y_m^D > y_m^C$ and $y_M^D > y_M^C$. 
We will demonstrate that \eqref{eq:coexist_cond1} implies the first holds, and directly contradicts the other three cases. We begin by examining the case $y_m^D < y_m^C$ to obtain a condition which implies $y_m^C>\frac{1}{2}$. To that end, notice Eqs.~(\ref{eq:y_m^C_case1}) and~(\ref{eq:y_m^D_case1}) both contain the term  $y^C_m$. Rearranging~\eqref{eq:y_m^D_case1} yields
\begin{equation}\label{eq_ydm}
    y^D_m \geq \tfrac{\beta(1-\bar{d}_D)y^C_m}{\beta(1-\bar{d}_D) + \lambda}.
\end{equation}
Substituting that condition into~\eqref{eq:y_m^C_case1} yields
\begin{equation}\label{eq:placeholder}
    y^C_m \geq \tfrac{B+\lambda}{A + B + \lambda},
\end{equation}
where $A = \beta(1-\underline{d}_C)$ and $B = \beta(1-\bar{d}_D)$. Observe that $y^C_m > \frac{1}{2}$ is achieved precisely when the right-hand (RH) side of the above equation is greater than one half, yielding $\lambda > \beta(\bar{d}_D -\underline{d}_C)$.

Concerning the case $y_M^D < y_M^C$, we now aim to obtain a condition which implies $y_M^D<\frac{1}{2}$. To achieve this goal, we rearrange~\eqref{eq:y_M^C_case1} for $y^C_M$, yielding
\begin{equation}\label{eq_ycM}
    y^C_M \leq \tfrac{\beta(1-\Bar{d}_C)y^D_M  + \lambda}{\beta(1-\Bar{d}_C) + \lambda},
\end{equation}
and then substitute it into~\eqref{eq:y_M^D_case1}. Rearranging yields
    $y^D_M \leq \frac{K}{K + H + \lambda}$,
with $H = \beta(1-\bar{d}_C)$ and $K = \beta(1-\underline{d}_D)$. Notice that $y^D_M<\frac{1}{2}$ is achieved when the RH side of the equation is less than half, resulting in $\lambda > \beta(\bar{d}_C-\underline{d}_D)$. 

We require two additional statements, which deal with $y_m^D > y_m^C$ and $y_M^D > y_M^C$. Without providing the exact calculations (which follow the same as before), we summarise the main steps. Concerning the case of $y_m^D > y_m^C$, we rearrange \eqref{eq:y_m^D_case2} for $y_m^D$, and then substitute into \eqref{eq:y_m^C_case2}. Rearranging will allow us to obtain
    $y_m^C \geq \frac{K+\lambda}{H+K+\lambda}$.
Using the same type of calculations as above, it can be shown that $\lambda > \beta(\underline{d}_D-\bar{d}_C)$ implies that $y_m^C > \frac{1}{2}$. Concerning the case of $y_M^D > y_M^C$, we start by rearranging \eqref{eq:y_M^C_case2} for $y_M^C$ and substituting into \eqref{eq:y_M^D_case2}. Additional calculations yield 
    $y_M^D \leq \frac{B}{A+B+\lambda}$.
Again, it can be shown that $\lambda > \beta(\underline{d}_C-\bar{d}_D)$ implies $y_M^D < \frac{1}{2}$.

To complete the proof of Part 1, we show Cases~2, 3 and 4 cannot hold under \eqref{eq:coexist_cond1}. 
\begin{itemize}
    \item Case 2 assumes $y_m^D > y_m^C$ and $y_M^D < y_M^C$. Under this assumption, our above analysis showed $\lambda > \beta(\underline{d}_D-\bar{d}_C)$ implies  $\frac{1}{2} < y_m^C < y_m^D$ (see paragraph immediately above). Our above analysis via \eqref{eq_ycM} also showed that $\lambda > \beta(\bar{d}_C-\underline{d}_D)$ implies $y_M^D < \frac{1}{2}$. Imposing $\lambda > \vert\beta(\bar{d}_C-\underline{d}_D)\vert$, which is precisely \eqref{eq:coexist_cond1}, creates a contradiction since $y_m^D < y_M^D$ by definition.
    \item Case 3 assumes $y_m^D < y_m^C$ and $y_M^D > y_M^C$. Under this assumption, the analysis around \eqref{eq:placeholder} establishes that $\lambda > \beta(\Bar{d}_D-\underline{d}_C)$ implies  $y_m^C > \frac{1}{2}$. At the same time, $\lambda > \beta(\underline{d}_C-\bar{d}_D)$ implies $y_M^D < \frac{1}{2}$ as noted in the paragraph above. Imposing $\lambda > \vert\beta(\bar{d}_C-\underline{d}_D)\vert$ thus creates a contradiction, since $y_m^C < y_M^C$ by definition.
    \item Case 4 assumes $y_m^D > y_m^C$ and $y_M^D > y_M^C$. Above, we showed that $\lambda > \beta(\underline{d}_D-\bar{d}_C)$ implies $y_m^C > \frac{1}{2}$. However, the above also establishes that $\lambda > \beta(\underline{d}_C-\bar{d}_D)$ implies $y_M^D < \frac{1}{2}$. Thus, \eqref{eq:coexist_cond1} would contradict the fact that $y_M^D > y_M^C$.
\end{itemize}


To summarise, under \eqref{eq:coexist_cond1}, the equilibrium vector $\vect y^*$ must be such that $y_m^D < y_m^C$ and $y_M^D < y_M^C$ (i.e. Case 1 holds), and further, $y_m^C > \frac{1}{2}$, and $y_M^D < \frac{1}{2}$. This shows that $\vect y^*$ exhibits coexistence w.r.t. $(\mathcal{V}^D, \mathcal V^C)$.

\textit{Part 2:} We now  prove that~\eqref{eq:coexist_cond3} is sufficient for $\vect{x}^*$ to be an equilibrium with coexistence w.r.t. $(\mathcal{V}^D, \mathcal{V}^C)$. Suppose that $\vect x^*$ is an equilibrium action vector such that $x_i^* = 1$ for $i\in \mathcal V^C$ and $x_j^* = 0$ for $j\in \mathcal V^D$. For any player~$i$ in $\mathcal{V}^C$, $x_i(t) = x_i(t+1) = 1$ for any $t\geq 0$ if and only if $\delta_i(\vect{y}(t)) > 0$, which from~\eqref{eq:discriminant} is implied by:
\begin{equation*}
    \sum\nolimits_{j\in \mathcal{V}}w_{ij}y_j^* > \tfrac{\alpha(1-\alpha)(1-\frac{r}{n})}{\beta\lambda} + \tfrac{1}{2},
\end{equation*}
which is in turn implied by
\begin{align}\label{eq:coop_delta}
    \underline{d}_C y^C_m + (1- \underline{d}_C)y^D_m &> \tfrac{\alpha(1-\alpha)(1-\frac{r}{n})}{\beta\lambda} + \tfrac{1}{2},
\end{align}
because $\sum_{j\in \mathcal{V}}w_{ij}y_j^* > \underline{d}_C y^C_m + (1- \underline{d}_C)y^D_m$ as established in Part~1. 
From~\eqref{eq_ydm} we get $y_m^D\geq \frac{B}{B+\lambda}y_m^C$.  Substituting this lower bound 
into~\eqref{eq:coop_delta} gives the sufficient condition
\begin{align}
     y^C_m &> \tfrac{2\alpha(1-\alpha)(1-\frac{r}{n})(B + \lambda) + \beta\lambda(B + \lambda)}{2\beta\lambda(\underline{d}_C(B + \lambda) + B(1- \underline{d}_C))}. \label{eq:delta_y_m_C}
\end{align}
Note that \eqref{eq:delta_y_m_C} is implied by
\begin{equation}\label{eq:delta_pos_cond}
    \tfrac{1}{2} > \tfrac{2\alpha(1-\alpha)(1-\frac{r}{n})(B + \lambda) + \beta\lambda(B + \lambda)}{2\beta\lambda(\underline{d}_C(B + \lambda) + B(1- \underline{d}_C))},
\end{equation}
because the first part of the proof established that $y_m^C > \frac{1}{2}$. Rearranging \eqref{eq:delta_pos_cond} yields
\begin{equation*}
    2\alpha(1-\alpha)(1-\tfrac{r}{n}) < \tfrac{-\beta\lambda^2(1-\underline{d}_C )}{\beta(1-\bar{d}_D)+\lambda},
\end{equation*}
which is a contradiction, since the left-hand side is positive and the RH side is negative.  This shows that the bound $y_m^C > \frac{1}{2}$ alone is not sufficient to establish \eqref{eq:delta_y_m_C}. 
We use the stronger  bound from \eqref{eq:placeholder}, which yields
\begin{equation*}
    \tfrac{B+\lambda}{A + B + \lambda} \big(\underline{d}_C + \tfrac{\beta(1- \underline{d}_C)(1-\bar{d}_D)}{\beta(1-\bar{d}_D) + \lambda} \big)> \tfrac{\alpha(1-\alpha)(1-\frac{r}{n})}{\beta\lambda} + \tfrac{1}{2}.
\end{equation*}
Rearranging yields the upper bound in~\eqref{eq:coexist_cond3}. Following a similar argument, $\forall i \in \mathcal{V}^D$ and $t\geq 0, x_i(t)  = x_i(t+1) = 0$ iff $\delta_i(\vect{y}(t)) \leq 0$, which from~\eqref{eq:discriminant} is implied by:
\begin{align}\label{eq:defect_delta}
    \underline{d}_D y^D_M + (1 - \underline{d}_D)y^C_M &\leq \tfrac{\alpha(1-\alpha)(1-\frac{r}{n})}{\beta\lambda} + \tfrac{1}{2},
\end{align}
Recall that $y^C_M$ is bounded from above by~\eqref{eq_ycM} and can be substituted into~\eqref{eq:defect_delta} to obtain that
\begin{equation}
    y^D_M \leq \tfrac{(H+\lambda)(2\alpha(1-\alpha)(1-\frac{r}{n}) + \beta\lambda) - 2\beta\lambda^2(1 - \underline{d}_D)}{2\beta\lambda(\underline{d}_D(H+\lambda) + H(1 - \underline{d}_D))}\label{eq:delta_y_M^D}
\end{equation}
implies~\eqref{eq:defect_delta}, which in turn implies that $\delta_i(\vect y(t)) \leq 0$. Now, \eqref{eq:delta_y_M^D} is implied by
\begin{equation*}
    \tfrac{(H+\lambda)(2\alpha(1-\alpha)(1-\frac{r}{n}) + \beta\lambda) - 2\beta\lambda^2(1 - \underline{d}_D)}{2\beta\lambda(\underline{d}_D(H+\lambda) + H(1 - \underline{d}_D))} > \tfrac{1}{2},
\end{equation*}
since Part~1 established that $y_M^D < \frac{1}{2}$. Rearranging yields the lower bound in~\eqref{eq:coexist_cond3}, which completes the proof.\qed

\subsection{Proof of Theorem~\ref{th:coexist2}}\label{th:coexist2_PROOF}
We show by induction the set of initial states defined in Assumption~\ref{assm:coexistence_IC} are in fact a positive invariant set of the dynamics if \eqref{eq:coexist_th_cond} holds, and thus the state $\vect z(t)$ exhibits coexistence w.r.t. $(\mathcal{V}^D, \mathcal{V}^C)$ for all $t$, eventually converging to a coexistence equilibrium. This proof involves two distinct parts, viz. showing that for $i \in \mathcal V^C$ and $k\in \mathcal V^D$, there holds i) $x_i(t) = 1\Rightarrow x_i(t+1) = 1$ and $x_k(t) = 0\Rightarrow x_k(t+1) = 0$, and ii) $y_i(t) \in (\frac{1}{2}+\theta,1] \Rightarrow y_i(t+1) > \frac{1}{2}+\theta$ and $y_k(t) \in [0,\frac{1}{2}-\theta) \Rightarrow y_k(t+1) < \frac{1}{2}-\theta$, respectively. Before doing so, we record the following observation. Considering the partition $(\mathcal{V}^D,\mathcal{V}^C)$ we can write~\eqref{eq:discriminant} as
\begin{align}\label{eq:delta_expression}
    \delta_i(\vect{y}(t)) = \alpha\big( \tfrac{r}{n}-1 \big) &+ \tfrac{\beta\lambda}{\beta+\lambda}\big(\sum\nolimits_{p\in \mathcal{V}^C}w_{ip}y_p(t) \notag \\
    & + \sum\nolimits_{q\in \mathcal{V}^D}w_{iq}y_q(t)-\tfrac{1}{2}\big).
\end{align}
To better understand how $\theta$ interacts with the model parameters and to simplify our expressions we define $Q:= \frac{\alpha(1-\frac{r}{n})(1-\alpha)}{\beta\lambda} +\frac{1}{2}$. Then, by rearranging~\eqref{eq:delta_expression}, observe if player~$i\in \mathcal{V}^C$ is active at time $t$, they will cooperate if
\begin{equation}\label{eq:delta_coop1}
    \sum\nolimits_{p\in \mathcal{V}^C}w_{ip}y_p(t) + \sum\nolimits_{q\in \mathcal{V}^D}w_{iq}y_q(t) > Q.
\end{equation}
Conversely, if player~$k\in \mathcal{V}^D$ is active at time $t$, they will defect if
\begin{equation}\label{eq:delta_defect}
    \sum\nolimits_{p\in \mathcal{V}^C}w_{kp}y_p(t) + \sum\nolimits_{q\in \mathcal{V}^D}w_{kq}y_q(t) \leq Q.
\end{equation}
The induction case begins with the hypothesis that, at an arbitrary time-step $t$,  $x_i(t) = 1$ and $y_i(t) \in (\frac{1}{2}+\theta,1]$, and $x_k(t) = 0$ and $y_k(t) \in [0,\frac{1}{2}-\theta)$, for $i \in \mathcal V^C$ and $k\in \mathcal V^D$, respectively; that is the state $\vect{z}(t)$ exhibits coexistence w.r.t. the partitioning $(\mathcal{V}^D,\mathcal{V}^C)$. The base case is satisfied due to Assumption~\ref{assm:coexistence_IC}. 

\textit{Part 1}: Suppose the player~$i$ active at time-step~$t$ belongs to $\mathcal{V}^C$. We show that $x_i(t+1) = 1$ iff \eqref{eq:delta_coop1} holds. Given our hypothesis that $y_i(t) \in (\frac{1}{2}+\theta,1]$ and $y_k(t) \in [0,\frac{1}{2}-\theta)$, then \eqref{eq:delta_coop1} is implied by $\sum_{p\in \mathcal{V}^C}w_{ip}(\frac{1}{2}+\theta)  > Q$. Rearranging for $\sum_{p\in \mathcal{V}^C}w_{ip}$ gives the first condition in~\eqref{eq:coexist_th_cond_1}. If instead the active player is $k \in \mathcal{V}^D$, we consider~\eqref{eq:delta_defect}. This inequality is implied by taking the worst-case of $y_p(t) = 1$ and $y_q(t) = \frac{1}{2}-\theta$. Rearranging for $\sum_{q\in \mathcal{V}^D}w_{kq}$ yields the first element on the right of~\eqref{eq:coexist_th_cond_2}. Thus, $\vect{x}(t+1)$ remains fixed and continues to exhibit coexistence w.r.t. $(\mathcal V^D, \mathcal V^C)$.

\textit{Part 2}: We prove that if~\eqref{eq:coexist_th_cond} is satisfied, then $y_i(t+1)>\frac{1}{2} + \theta$ for all~$i$ in $\mathcal{V}^C$ and $y_k(t+1)<\frac{1}{2}-\theta$ for all~$k$ in $\mathcal{V}^D$. 
Suppose the player active at time-step $t$ is an arbitrary player~$i \in \mathcal{V}^C$. As established above, the first element of maximum set in \eqref{eq:coexist_th_cond_1} ensures that~\eqref{eq:delta_coop1} is satisfied, and thus $\delta_i(\vect{y}(t))>0$. Furthermore, the partition $(\mathcal{V}^D,\mathcal{V}^C)$ and opinion update in~\eqref{eq:update_no_prej}, imply  
\begin{equation*}
    y_i(t+1) = \tfrac{\beta \big(\sum_{p\in \mathcal{V}^C}w_{ip}y_p(t) + \sum_{q\in \mathcal{V}^D}w_{iq}y_q(t) \big) + \lambda}{\beta + \lambda},
\end{equation*}
and thus $y_i(t+1) > \frac{1}{2}+\theta$ is equivalent to 
\begin{equation}\label{eq:temp_01}
    \tfrac{\beta \big(\sum_{p\in \mathcal{V}^C}w_{ip}y_p(t) + \sum_{q\in \mathcal{V}^D}w_{iq}y_q(t) \big) + \lambda}{\beta + \lambda} > \tfrac{1}{2}+\theta.
\end{equation}
Since our hypothesis is that $y_i(t) \in (\frac{1}{2}+\theta,1]$ and $y_k(t) \in [0,\frac{1}{2}-\theta)$, then \eqref{eq:temp_01} is implied by
\begin{equation*}
    \tfrac{\beta \big(\sum_{p\in \mathcal{V}^C}w_{ip}(\frac{1}{2}+\theta)\big) + \lambda}{\beta + \lambda} > \tfrac{1}{2}+\theta.
\end{equation*}
Rearranging for $\sum_{p\in \mathcal{V}^C}w_{ip}$ yields the second element in the maximum set in~\eqref{eq:coexist_th_cond_1}. If instead the active player is some arbitrary player $k \in \mathcal{V}^D$, we reverse the inequality in \eqref{eq:temp_01} and replace the right side by $\frac{1}{2}-\theta$, and replace the index $i$ with $k$. Given~\eqref{eq:delta_defect} holds, from the opinion update in~\eqref{eq:update_no_prej} we also remove the $\lambda$ in the numerator. Rearranging for $\sum_{q\in \mathcal{V}^D}w_{kq}$ yields the second element in the maximum set in~\eqref{eq:coexist_th_cond_2}. 

To complete the proof, note that Part~1 ensures the action vector remains fixed ($\vect{x}(t)=\vect{x}(t+1)$); i.e. it continues to exhibit coexistence w.r.t. $(\mathcal{V}^D, \mathcal V^C)$. Lemma~\ref{lemma:unique_opinion_equilibrium} establishes that the opinion vector converges to some equilibrium, $\vect{y}^*$. Part~2 ensures that $\vect{y}^*$ exhibits coexistence w.r.t. $(\mathcal{V}^D, \mathcal V^C)$.\qed

\end{document}